\documentclass[11pt]{amsart}

\usepackage[utf8]{inputenc}
\usepackage{amsmath,amssymb,amsthm,mathtools}
\usepackage{enumitem}
\usepackage[margin=2.8cm]{geometry}
\usepackage[colorlinks=true,linkcolor=blue,citecolor=blue,urlcolor=blue]{hyperref}

\newtheorem{theorem}{Theorem}[section]
\newtheorem{proposition}[theorem]{Proposition}
\newtheorem{lemma}[theorem]{Lemma}
\newtheorem{corollary}[theorem]{Corollary}
\newtheorem{mainthm}{Theorem}
\theoremstyle{definition}

\newtheorem{remark}[theorem]{Remark}
\newtheorem{example}[theorem]{Example}

\numberwithin{equation}{section}
\newcommand{\N}{\mathbb{N}}
\newcommand{\C}{\mathbb{C}}
\newcommand{\mon}{\operatorname{mon}}
\newcommand{\Hi}{H_\infty}
\newcommand{\Hb}{H_b}
\newcommand{\Pol}{\mathcal{P}}
\newcommand{\Rein}{\mathcal{R}}
\newcommand{\B}{\mathbf{B}}
\newcommand{\Bbar}{\overline{\mathbf{B}}}
\newcommand{\LL}{\mathfrak{L}}
\newcommand{\NN}{\mathfrak{N}}
\newcommand{\Adm}{\mathcal{A}}
\newcommand{\tn}[1]{|\!|\!|#1|\!|\!|}
\newcommand{\1}{\mathbf{1}}
\DeclareMathOperator{\supp}{supp}

\begin{document}

\title[Monomial convergence in $\ell_{r,s}$ for $r>2$]{Monomial convergence in $\ell_{r,s}$ for $r>2$}
\hypersetup{pdftitle={Monomial convergence in lr,s for r>2}, pdfauthor={Martín Mansilla}}

\author{Mart\'in Mansilla}
\address{Departamento de Matem\'atica, Facultad de Cs. Exactas y Naturales, Universidad de Buenos Aires and IAM-CONICET. Saavedra 15 (C1083ACA) C.A.B.A., Argentina}
\email{mmansilla@dm.uba.ar}


\begin{abstract}
For $2<r<\infty$ and $2\le s\le\infty$ we give a full characterization of the set of monomial convergence for $\Hb(\ell_{r,s})$, the space of entire functions of bounded type over the Lorentz space $\ell_{r,s}$. We prove that this set is given by the sequences $z$ such that
\[
\sup_{n\ge1}\frac{\|(z_1^*,\dots,z_n^*)\|_{\ell^n_{\varphi(r),\varphi(s)}}}{\sqrt{\log(n+1)}}<\infty,
\]
where $\varphi(t)=\big(\frac12+\frac1t\big)^{-1}$ and $z^*$ is the decreasing reordering for $z$. We also give a description of $\mon\Hi(B_{\ell_{r,s}})$ up to constants, and we prove an upper estimate valid for every symmetric sequence space. For $s=r$ we obtain a description of $\mon\Hb(\ell_r)$ for $2<r<\infty$ which complements the one for $1<r\le2$ given in 2021 by Galicer, Muro, Sevilla-Peris and the author; this description of $\mon\Hb(\ell_r)$ was obtained independently by Z.~Wang with a different method, whereas bounded holomorphic functions, and in particular $\mon\Hi(B_{\ell_r})$, are not considered in his work. The proof of the lower inclusion relies on a multiscale factorization in which the weights depend on the degree of the polynomials. We show that such a dependence is unavoidable when $s<\infty$: the inclusion $\ell_{r,s}\cdot\mon\Hb(\ell_\infty)\subset\mon\Hb(\ell_{r,s})$ given by the multiplier principle is strict, whereas it is an equality for $s=\infty$.
\end{abstract}

\maketitle

\section{Introduction}\label{sec:intro}

Power series in infinitely many variables are present from the very beginning of infinite-dimensional complex analysis. In his 1909 program, Hilbert~\cite{Hil09} proposed the study of functions given by power series $\sum_\alpha c_\alpha z^\alpha$, where $z=(z_n)_n$ is a sequence and $z^\alpha=z_1^{\alpha_1}\cdots z_n^{\alpha_n}$ runs through all the monomials. It soon became evident that, unlike the finite-dimensional case, a holomorphic function on the unit ball of an infinite-dimensional sequence space is not, in general, represented by its monomial expansion at every point: Toeplitz~\cite{Toe13} proved that the monomial expansion of a $2$-homogeneous polynomial bounded in the ball of $c_0$ may not converge absolutely at certain points of $c_0$. In parallel, Bohr~\cite{Boh13} discovered a profound connection between monomial series expansions and absolute convergence of Dirichlet series; this link led to the solution of Bohr's absolute convergence problem due to Bohnenblust and Hille~\cite{BH31}. We recommend the monograph~\cite{DGMSP19} for a complete discussion about this deep connection.

A \emph{Banach sequence space} is a vector space $X\subset\C^\N$ together with a norm $(X,\|\cdot\|_X)$ such that it is a Banach space, the inclusions $\ell_1\subset X\subset\ell_\infty$ have norm one and whenever $|x|\le|y|$ coordinate-wise, if $y\in X$, then $x\in X$ and $\|x\|_X\le\|y\|_X$. If we take $\Rein$ as the whole space $X$ or its ball $B_X$ and $f\colon\Rein\to\C$ is a holomorphic function, then there is a well-defined sequence of monomial coefficients for $f$ that we denote $(c_\alpha(f))_{\alpha\in\N_0^{(\N)}}$ and for which it holds $f(z)=\sum_\alpha c_\alpha(f)z^\alpha$ whenever $z\in\Rein$ is a finite support sequence. Given a family $\mathcal F(\Rein)$ of holomorphic functions in $\Rein$, we may define its \emph{set of monomial convergence} as
\[
\mon\mathcal F(\Rein):=\Big\{z\in\C^\N:\ \sum_{\alpha\in\N_0^{(\N)}}|c_\alpha(f)z^\alpha|<\infty\ \text{ for every }f\in\mathcal F(\Rein)\Big\}.
\]
The systematic study of these sets began with the work of Defant, Maestre and Prengel~\cite{DMP09}. In this article we will focus on the families of holomorphic functions given by $\Hi(B_X)$, the holomorphic and bounded functions in the open ball $B_X$, and $\Hb(X)$, the entire functions over $X$ which are bounded on every bounded set of $X$.

Complete descriptions for these sets are scarce. For $X=\ell_1$, the works of Ryan~\cite{Rya87} and Lempert~\cite{Lem99} establish that $\mon\Hi(B_{\ell_1})=B_{\ell_1}$ and $\mon\Hb(\ell_1)=\ell_1$. For $X=\ell_\infty$ (or equivalently, $c_0$), Bayart, Defant, Frerick, Maestre and Sevilla-Peris~\cite{BDFMS17} proved the remarkably precise description
\begin{equation}\label{eq:BDFMS}
\B\subset\mon\Hi(B_{\ell_\infty})\subset\Bbar,
\end{equation}
where $z^*$ denotes the decreasing reordering for $z$,
\[
\B:=\Big\{z\in B_{\ell_\infty}:\ \limsup_{n\to\infty}\frac1{\log n}\sum_{k=1}^n(z_k^*)^2<1\Big\}\ \text{and}\ \Bbar:=\Big\{z\in\overline{B_{\ell_\infty}}:\ \limsup_{n\to\infty}\frac1{\log n}\sum_{k=1}^n(z_k^*)^2\le1\Big\}.
\]
In that article they also proved that $\mon\Pol(^m\ell_\infty)=\ell_{\frac{2m}{m-1},\infty}$.

For $X=\ell_r$ with $1<r<\infty$ the picture was still incomplete. Taking into account the notation
\[
\varphi(t):=\Big(\frac12+\frac1t\Big)^{-1},\qquad1\le t\le\infty,
\]
Defant, Maestre and Prengel~\cite[Example~4.9]{DMP09} showed that $\ell_1\cap B_{\ell_r}\subset\mon\Hi(B_{\ell_r})\subset\ell_{1+\varepsilon}$ for $1\le r\le2$, and $\ell_{\varphi(r)}\cap B_{\ell_r}\subset\mon\Hi(B_{\ell_r})\subset\ell_{\varphi(r)+\varepsilon}$ for $2\le r<\infty$. Bayart, Defant and Schl\"uters~\cite{BDS19} gave sharper inclusions. Among other results, they showed that, for $2\le r\le\infty$ and $\theta>0$,
\begin{equation}\label{eq:BDS-lower}
\Big(\frac1{n^{1/2}\log(n+2)^\theta}\Big)_n\cdot B_{\ell_r}\subset\mon\Hi(B_{\ell_r}),
\end{equation}
replacing $n^{1/2}\log(n+2)^\theta$ and $\theta>0$ with $n^{1/r'}\log(n+2)^{\theta/r'}$ and $\theta>1/2$ when $1\le r\le2$. They also showed that $\mon\Pol(^m\ell_{r,\infty})=\ell_{(\frac{m-1}{2m}+\frac1r)^{-1},\infty}$ for $2\le r\le\infty$ (see also~\cite{DMP09,Sch15}). For $1<r\le2$, Galicer, Muro, Sevilla-Peris and the author of this article~\cite{GMMSP21} obtained the exact description
\begin{equation}\label{eq:GMMSP}
\mon\Hb(\ell_r)=\Big\{z\in\C^\N:\ \sup_{n\ge1}\frac1{\log(n+1)^{1-1/r}}\sum_{k=1}^nz_k^*<\infty\Big\},
\end{equation}
together with a description of $\mon\Hi(B_{\ell_r})$ in the spirit of~\eqref{eq:BDFMS} which, in particular, allows every $\theta>0$ in the case $1<r\le2$ for~\eqref{eq:BDS-lower}. For $r>2$ this was still an open problem. Lorentz spaces have already appeared in this context for a description of $\mon\Pol(^m\ell_{r,\infty})$ mentioned above. In the author's PhD thesis~\cite{Man19} a characterization of $\mon\Hb(\ell_{r,\infty})$ is given, whereas for $\ell_{r,s}$ with $s<\infty$ (in particular for $\ell_r$) sharp bounds but not complete descriptions were given.

In this article we describe $\mon\Hb(\ell_{r,s})$, and $\mon\Hi(B_{\ell_{r,s}})$ up to constants, for $2<r<\infty$ and $2\le s\le\infty$, a range which contains the spaces $\ell_r=\ell_{r,r}$, and we show that for $s<\infty$ these sets cannot be described by means of a factorization with a single weight, as the one used in~\cite{Man19}. Very recently, and independently of the present work, Wang~\cite{Wan26} obtained the description of $\mon\Hb(\ell_r)$ for $2<r<\infty$ with a different method; bounded holomorphic functions on $B_{\ell_r}$, on the other hand, are not considered in~\cite{Wan26} (see the comments after Theorem~\ref{thmB}).

\subsection*{Main results}
For $1\le p<\infty$, $1\le q\le\infty$ and some \emph{symbol} $\Psi\colon\N\to(0,\infty)$ we consider the Banach sequence space
\[
X_{p,q}(\Psi):=\Big\{z\in\ell_\infty:\ \|z\|_{X_{p,q}(\Psi)}:=\sup_{n\in\N}\frac{\|(z_1^*,\dots,z_n^*)\|_{\ell^n_{p,q}}}{\Psi(n)}<\infty\Big\},
\]
and
\[
\LL^{p,q}_\Psi(z):=\limsup_{n\to\infty}\frac{\|(z_1^*,\dots,z_n^*)\|_{\ell^n_{p,q}}}{\Psi(n)}.
\]
Whenever $p=q=1$ this space coincides with the Marcinkiewicz space $m_\Psi$. We will consider the special symbol $\Psi_2(n):=\log(n+1)^{1/2}$; then our main result is the following (the norm $\tn{\cdot}_{r,s}$ is the usual for $\ell_{r,s}$; see Section~\ref{subsec:lorentz}).

\begin{mainthm}\label{thmA}
Let $2<r<\infty$ and $2\le s\le\infty$ or $r=s=\infty$, and let $p=\varphi(r)$, $q=\varphi(s)$. Then
\[
\mon\Hb(\ell_{r,s})=X_{\varphi(r),\varphi(s)}(\Psi_2).
\]
Moreover, there are constants $A_1,A_2>0$, depending only on $r$ and $s$, such that
\[
\Big\{z:\ \tn{z}_{r,s}<\tfrac13,\ \LL^{p,q}_{\Psi_2}(z)<A_1\Big\}\subset\mon\Hi(B_{\ell_{r,s}})\subset\Big\{z:\ \tn{z}_{r,s}\le1,\ \LL^{p,q}_{\Psi_2}(z)\le A_2\Big\}.
\]
The inclusions $\mon\Hi(B_{\ell_{r,s}})\subset\{\tn{z}_{r,s}\le1,\ \LL^{p,q}_{\Psi_2}(z)\le A_2\}$ and $\mon\Hb(\ell_{r,s})\subset X_{\varphi(r),\varphi(s)}(\Psi_2)$ hold for every $2<r\le\infty$ and $2\le s\le\infty$.
\end{mainthm}

Taking $s=r$, and using that $\varphi(r)=\frac{2r}{r+2}$, we obtain the following description of $\mon\Hb(\ell_r)$.

\begin{mainthm}\label{thmB}
For $2\le r\le\infty$,
\[
\mon\Hb(\ell_r)=\Big\{z\in\ell_\infty:\ \sup_{n\in\N}\frac1{\sqrt{\log(n+1)}}\Big(\sum_{k=1}^n(z_k^*)^{\frac{2r}{r+2}}\Big)^{\frac{r+2}{2r}}<\infty\Big\}.
\]
In particular, $\big(k^{-\frac12-\frac1r}\log(k+1)^{-\beta}\big)_k\in\mon\Hb(\ell_r)$ if and only if $\beta\ge\frac1r$.
\end{mainthm}

For $r=2$, Theorem~\ref{thmB} reads $\mon\Hb(\ell_2)=m_{\Psi_2}$, which is~\eqref{eq:GMMSP} for $r=2$; that is, the descriptions for $r\le2$ and $r\ge2$ coincide at $r=2$. The second sentence solves the critical case $\beta=1/r$ of the dichotomy in~\cite{BDS19} for bounded type holomorphic functions.

As we mentioned above, the description of $\mon\Hb(\ell_r)$ for $2<r<\infty$ in Theorem~\ref{thmB} has been obtained independently by Wang~\cite[Proposition~5.8]{Wan26}, who also describes the set of monomial convergence of the family of all holomorphic functions on any Reinhardt domain of $\ell_r$~\cite[Theorem~5.1 and Corollary~5.11]{Wan26}; in particular, the second sentence of Theorem~\ref{thmB} can also be derived from~\cite{Wan26}. The methods are different: the lower estimate in~\cite{Wan26} is based on a coefficient inequality obtained from~\cite[Theorem~3.2]{BDS19} together with a combinatorial argument, whereas ours relies on a multiscale factorization (see the ideas of the proofs below), which works for the whole scale of spaces $\ell_{r,s}$. We emphasize that the sets $\mon\Hi(B_{\ell_{r,s}})$ are not studied in~\cite{Wan26}, not even for $r=s$. Since $\Hi(B_{\ell_r})$ is contained in the family of all holomorphic functions on $B_{\ell_r}$, the set described in~\cite[Corollary~5.11]{Wan26} is contained in $\mon\Hi(B_{\ell_r})$; however, it only contains sequences $z$ with $\|(z_1^*,\dots,z_n^*)\|_{\ell^n_{\varphi(r)}}=o(\sqrt{\log n})$, and the inclusion is strict (see the comments after Corollary~\ref{cor:lr}). Hence the inclusions for $\mon\Hi(B_{\ell_{r,s}})$ in Theorem~\ref{thmA} are new also for $\ell_r$: to the best of our knowledge, for $2<r<\infty$ they give the first description of $\mon\Hi(B_{\ell_r})$ up to constants. More precisely, Theorem~\ref{thmA} implies the existence of constants $c_1,c_2>0$ such that
\[
c_1\cdot\B_{r,s}\subset\mon\Hi(B_{\ell_{r,s}})\subset c_2\cdot\B_{r,s},
\]
where
\[
\B_{r,s}:=\Big\{z\in B_{\ell_{r,s}}:\ \limsup_{n\to\infty}\frac{\|(z_1^*,\dots,z_n^*)\|_{\ell^n_{\varphi(r),\varphi(s)}}}{\sqrt{\log n}}<1\Big\}.
\]
For $2<r=s<\infty$ this gives the closest known result to the conjecture suggested in~\cite[Remark~5.8]{BDS19}.

The upper inclusion is a particular case of a general bound. Given a symmetric Banach sequence space $X$ and $y\in\C^n$ we may consider
\[
N^X_n(y):=\sup\Big\{\sum_{k=1}^n|\xi_ky_k|:\ \xi\in\C^n,\ \big\|D_\xi\colon X_n\to\ell_2^n\big\|\le1\Big\},
\]
where $X_n=(\C^n,\|\cdot\|_X)$ and $D_\xi$ is the diagonal operator $x\mapsto(\xi_kx_k)_k$. Then, as stated in Theorem~\ref{thm:upper-general}, if $X$ has the Fatou property,
\[
\mon\Hi(B_X)\subset\Big\{z\in\overline{B}_X:\ \limsup_{n\to\infty}\frac{N^X_n(z_1^*,\dots,z_n^*)}{\sqrt{\log n}}\le1\Big\}.
\]
For $X=\ell_\infty$ it holds that $N^X_n=\|\cdot\|_{\ell_2^n}$, which is exactly the upper inclusion of equation~\eqref{eq:BDFMS}; for $X=\ell_{r,s}$ as in Theorem~\ref{thmA} we have $N^X_n(y)\asymp\|y\|_{\ell^n_{\varphi(r),\varphi(s)}}$ for every non-increasing $y$.

The lower inclusion is based on a quantitative estimation for the coefficients of homogeneous polynomials (Theorem~\ref{thm:coef}), which can be seen, as in~\cite{DMP09,GMM20a}, as an estimation for mixed unconditionality constants: for any non-increasing $z\in[0,\infty)^n$ and any $m$-homogeneous polynomial $P$ in $n$ variables,
\[
\sum_{|\alpha|=m}|c_\alpha(P)|z^\alpha\le e\,m\,\big(\Omega\,\|z\|_{X_{\varphi(r),\varphi(s)}(\Psi_2)}\big)^m\sup_{x\in B_{\ell^n_{r,s}}}|P(x)|,
\]
with $\Omega$ depending only on $r$ and $s$. To prove this estimation we factorize $z=W\cdot u$ where $W$ is a fixed element of the ball of $\ell_{r,s}$, and then we consider the polynomial $x\mapsto P(W\cdot x)$ induced by this factorization and the well-known inequality of~\cite{BDFMS17} for polynomials defined in $\ell_\infty$. The key point in the argument, and the main new ingredient of this article, is that we allow $W=W^{(m)}$ to depend on the degree $m$: we obtain this behavior using optimal factorizations of $z$ in the scales $\exp(2^{j+1}m)$, $j\ge0$. The following result shows that a factorization of this type is necessary.

\begin{mainthm}\label{thmC}
Let $2<r<\infty$, then
\[
\mon\Hb(\ell_{r,\infty})=\ell_{r,\infty}\cdot\mon\Hb(\ell_\infty)=\Big\{z:\ \sup_n\frac1{\sqrt{\log(n+1)}}\Big(\sum_{k=1}^nk^{2/r}(z_k^*)^2\Big)^{1/2}<\infty\Big\},
\]
whereas for $2\le s<\infty$ the inclusion $\ell_{r,s}\cdot\mon\Hb(\ell_\infty)\subset\mon\Hb(\ell_{r,s})$ is strict. In particular, $\ell_r\cdot\mon\Hb(\ell_\infty)\subsetneq\mon\Hb(\ell_r)$.
\end{mainthm}

Here $\ell_{r,s}\cdot Y$ denotes the set of coordinate-wise products, and the inclusion $\ell_{r,s}\cdot\mon\Hb(\ell_\infty)\subset\mon\Hb(\ell_{r,s})$ is given by the multiplier principle~\cite{BDS19} (Lemma~\ref{lem:multiplier}). A factorization $z=W\cdot u$ with only one weight $W\in\ell_{r,s}$ and $u\in\mon\Hb(\ell_\infty)$ exists for $s=\infty$, but not, in general, for $s<\infty$; this explains why the approach based on only one weight used in~\cite{Man19} gave pretty sharp bounds but not a complete characterization for $s<\infty$.

\subsection*{Ideas of the proofs}
For the upper inclusion we fix $n$ coordinates carrying the $n$ largest values of $|z|$ and test against $P\circ D_\xi$, where $P$ is a random polynomial of degree $m$ on $\ell_2^n$ (Theorem~\ref{thm:bayart}) and $D_\xi\colon X\to\ell_2^n$ is a diagonal operator of norm at most one. Since $\|P\|\lesssim\sqrt{n\,m!\log m}$, while the sum of the moduli of the monomial terms of $P\circ D_\xi$ at $|z|$ equals $\big(\sum_k\xi_k|z_k|\big)^m$, the choice $m\approx\log n$ gives $\sum_k\xi_k|z_k|\lesssim\sqrt{\log n}$. The supremum over $\xi$ is a norm $N^X_n$ which, for $X=\ell_{r,s}$, is equivalent on non-increasing vectors to the quasi-norm of $\ell^n_{\varphi(r),\varphi(s)}$; this is where the indices $\varphi(r),\varphi(s)$ come from.

\emph{Factorization at a fixed scale.} Conversely, if $z=W\cdot u$ with $W$ in a fixed multiple of $B_X$, then $x\mapsto P(W\cdot x)$ is bounded on the polydisc, and an inequality from~\cite{BDFMS17} reduces the estimation of $\sum|c_\alpha(P)|z^\alpha$ to the control of the partial sums $\sum_{i\le k}u_i^2$. Given a scale $K$, an essentially optimal weight $W$ for minimizing $\sum_{i\le K}(z_i^*/W_i)^2$ under the constraint $\tn{W}_{r,s}\le1$ can be found explicitly (Lemma~\ref{lem:perscale}), and the minimum is comparable to $\|(z_1^*,\dots,z_K^*)\|^2_{\ell^K_{\varphi(r),\varphi(s)}}$; for $s=r$ this is, up to normalization, the factorization $z=z^{\frac r{r+2}}\cdot z^{\frac2{r+2}}$ used in~\cite{GMM20a} for mixed Bohr radii.

\emph{Weights depending on the degree.} The optimal weight depends on $K$, and for $s<\infty$ no single weight works for all scales at once (Theorem~\ref{thmC}). However, for $m$-homogeneous polynomials only the coordinates up to approximately $e^m$ carry the main part of the estimate. We then use, for each degree $m$, the optimal weight at the scale $e^{2m}$ on the first coordinates, and we glue to it the optimal weights at the scales $e^{2^{j+1}m}$, $j\ge1$, damped by the factors $2^{-j/4}$, on the subsequent blocks (Lemma~\ref{lem:multiscale}). The loss in the tail is compensated by the fast decay of the coordinates there.

\emph{From $\Hi$ to $\Hb$.} Finally, for every Banach sequence space $X$ we use the identity
\begin{equation}\label{eq:intro-union}
\mon\Hb(X)=\bigcup_{t>0}t\cdot\mon\Hi(B_X)
\end{equation}
(Proposition~\ref{prop:union}), which allows us to pass freely from functions bounded on the ball to entire functions of bounded type and vice versa.

The article is organized as follows. Section~\ref{sec:prelim} contains the preliminaries, including~\eqref{eq:intro-union}. In Section~\ref{sec:main} we state the results in detail and compare them with~\cite{Wan26}. Section~\ref{sec:upper} contains the upper inclusion, Section~\ref{sec:lower} the multiscale factorization and the lower inclusion, and Section~\ref{sec:further} the case $s=\infty$, the strictness of the multiplier principle and examples.

\section{Preliminaries}\label{sec:prelim}

Let us fix the notation we use for different kinds of asymptotic behavior for sequences indexed by the homogeneity degree $m$. Let $(a_m)_{m\ge1}$, $(b_m)_{m\ge1}$ be two sequences of non-negative real numbers; we write
\[
a_m\lesssim b_m
\]
when there exists a constant $C>0$, independent from $m$, such that $a_m\le Cb_m$ for every value of $m$; and we write
\[
a_m\lesssim_{C^m}b_m
\]
when there is a constant $C>0$, independent from $m$, such that $a_m\le C^mb_m$ for every value of $m$. Whenever there is a positive constant $C>0$ such that $x_i=Cy_i$ for every $i\in\N$ we denote this using $x_i\propto y_i$.

\subsection{Re-orderings on a sequence space}
Let us denote by $e_k$ the $k$-th canonical vector and by $\pi_nz:=(z_1,\dots,z_n,0,0,\dots)$ the projection to the first $n$ coordinates; we identify $\C^n$ with the space of sequences supported on $\{1,\dots,n\}$. Given $z\in\ell_\infty$, its \emph{decreasing reordering} is
\[
z_n^*:=\inf\Big\{\sup_{j\in\N\setminus J}|z_j|:\ J\subset\N,\ |J|<n\Big\},\qquad n\in\N.
\]
It is easy to see $z^*$ is in fact non-increasing, $\lim_nz_n^*=\limsup_j|z_j|$, and that $|x|\le|y|$ implies $x^*\le y^*$. Given a positive number $\varepsilon>0$ and $n\in\N$, we may pick inductively $j_1,\dots,j_n$ such that $|z_{j_k}|\ge z_k^*-\varepsilon$ for $k=1,\dots,n$. In the case $z\in c_0$, there exists an injective function $\sigma\colon\N\to\N$ such that $|z_{\sigma(k)}|=z_k^*$ for every $k\in\N$ and $\supp z\subset\sigma(\N)$. For coordinate-wise products of a pair of sequences it holds $(xy)^*_{j+k-1}\le x_j^*y_k^*$. We will also need the well-known Hardy--Littlewood reordering inequality~\cite[Theorem~368]{HLP52}: $\sum_k|x_ky_k|\le\sum_kx_k^*y_k^*$.

A Banach sequence space $X$ is \emph{symmetric} if $\|x\|_X=\|x^*\|_X$ for every $x\in X$; also, we say it has the \emph{Fatou property}, or just the (F) property, if a sequence $z\in\C^\N$ belongs to $X$ whenever $\sup_n\|\pi_nz\|_X<\infty$, and in that case $\|z\|_X=\sup_n\|\pi_nz\|_X$.

\subsection{Lorentz sequence spaces}\label{subsec:lorentz}
For $1\le p,q\le\infty$ and $z\in\ell_\infty$ we consider the following quasi-norms
\[
\|z\|_{p,q}:=\Big(\sum_{n=1}^\infty\big(n^{\frac1p-\frac1q}z_n^*\big)^q\Big)^{1/q}\quad(q<\infty),\qquad\|z\|_{p,\infty}:=\sup_nn^{1/p}z_n^*,
\]
with the convention $1/\infty=0$ and the Banach sequence spaces $\ell_{p,q}:=\{z\in\ell_\infty:\ \|z\|_{p,q}<\infty\}$; notice that $\ell_{p,p}=\ell_p$ and $\ell_{\infty,\infty}=\ell_\infty$. We use $\ell^n_{p,q}$ to denote the projection to the first $n$ coordinates of $\ell_{p,q}$, or in other words $\C^n$ with the norm induced by its inclusion in $\ell_{p,q}$. The quasi-norm previously defined $\|\cdot\|_{p,q}$ is in fact a norm whenever $q\le p$, due to the non-increasing property of the weights $n^{q/p-1}$. When $p<q$ this fact is not true; in that case, we use
\[
\|z\|^\star_{p,q}:=\Big\|\Big(n^{\frac1p-\frac1q}\,\frac1n\sum_{k\le n}z_k^*\Big)_n\Big\|_{\ell_q},
\]
which is a norm and fulfills the following condition $\|z\|_{p,q}\le\|z\|^\star_{p,q}\le c_{p,q}\|z\|_{p,q}$ for $1<p<\infty$ (see~\cite[Chapter~4, Section~4]{BS88}). We may then, for $2<p\le\infty$ and $2\le q\le\infty$, consider in $\ell_{p,q}$ the norm
\[
\tn{z}_{p,q}:=\begin{cases}\|z\|_{p,q}&\text{if }q\le p,\\[2pt] \|z\|^\star_{p,q}&\text{if }q>p.\end{cases}
\]
With this as the norm of the space, $\ell_{p,q}$ is a symmetric Banach sequence space, with the Fatou property in the case $(p,q)\ne(\infty,\infty)$, and $\|z\|_{p,q}\le\tn{z}_{p,q}$ for every $z$. The sets of monomial convergence of $\Hi(B_X)$ depend on the chosen norm up to equivalence constants; these constants are considered in the statements of our results.

\begin{lemma}\label{lem:fund}
Given $1\le p<\infty$ and $1\le q<\infty$ there is $\lambda=\lambda_{p,q}\ge1$ such that
\[
\lambda^{-1}n^{1/p}\le\|\1_n\|_{\ell^n_{p,q}}\le\lambda n^{1/p},\quad\text{for every }n\in\N,
\]
where $\1_n=(1,\dots,1)\in\C^n$. This implies that, given a non-increasing sequence $y\in[0,\infty)^n$,
\begin{equation}\label{eq:pointwise}
y_n\le\lambda\,n^{-1/p}\,\|y\|_{\ell^n_{p,q}}.
\end{equation}
For $p=q$ we may take $\lambda=1$.
\end{lemma}

\begin{proof}
Notice that $a=q/p>0$ and $\|\1_n\|^q_{p,q}=\sum_{k=1}^nk^{a-1}$. For $a\ge1$ the function $x^{a-1}$ is non-decreasing, so we have
\[
\frac{n^a}a=\int_0^nx^{a-1}\le\sum_{k=1}^nk^{a-1}\le nn^{a-1}=n^a.
\]
For $a<1$ the function $x^{a-1}$ is decreasing, so it holds
\[
n^a=n^{a-1}n\le\sum_{k=1}^nk^{a-1}\le\int_0^nx^{a-1}=\frac{n^a}a.
\]
Considering both cases at once and taking the $1/q$ power we have
\[
\min\{1,a^{-1}\}^{1/q}n^{1/p}\le\|\1_n\|_{\ell^n_{p,q}}\le\max\{1,a^{-1}\}^{1/q}n^{1/p}.
\]
For the second statement of the lemma we use the pointwise bound $y\ge y_n\1_n$ and the fact that both vectors are non-increasing, then
\[
\lambda^{-1}n^{1/p}|y_n|\le|y_n|\|\1_n\|_{\ell^n_{p,q}}\le\|y\|_{\ell^n_{p,q}}.\qedhere
\]
\end{proof}

We state the following result as a remark for later reference and prove it for completeness; it is basically the fact that $\ell_{p',q'}$ is isomorphic to the K\"othe dual of $\ell_{p,q}$.

\begin{remark}\label{lem:duality}
Let $1\le p,q\le\infty$ and $x,\xi\in\C^n$, then $\sum_k|\xi_kx_k|\le\|\xi\|_{\ell^n_{p',q'}}\|x\|_{\ell^n_{p,q}}$. Conversely, adding the condition that $p\notin\{1,\infty\}$, there is $A_2=A_2(p,q)\ge1$, not depending on $n$, such that, for every non-increasing $x\in[0,\infty)^n$ it holds
\[
\|x\|_{\ell^n_{p,q}}\le A_2\sup\Big\{\sum_{k=1}^n\xi_kx_k:\ \xi\in[0,\infty)^n,\ \|\xi\|_{\ell^n_{p',q'}}\le1\Big\}.
\]
\end{remark}

\begin{proof}
Using the Hardy--Littlewood and H\"older inequalities with exponents $q,q'$,
\[
\sum_k|\xi_kx_k|\le\sum_k\big(k^{\frac1{p'}-\frac1{q'}}\xi_k^*\big)\big(k^{\frac1p-\frac1q}x_k^*\big)\le\|\xi\|_{p',q'}\|x\|_{p,q},
\]
as $\frac1{p'}-\frac1{q'}+\frac1p-\frac1q=0$. For the converse, the discrete quasi-norm in $\ell^n_{p,q}$ is equivalent, with constants depending only on $p,q$, to the quasi-norm in the Lorentz space $L^{p,q}$ over $\{1,\dots,n\}$ with the counting measure (using that $\int_{k-1}^kt^{q/p-1}dt\asymp k^{q/p-1}$ uniformly in $k$). The positive integers together with their power set and the counting measure form a resonant measure space; then, by~\cite[Chapter~4, Theorem~4.7]{BS88}, the K\"othe dual of $L^{p,q}$ is $L^{p',q'}$, with equivalence constants depending only on $p$ and $q$.
\end{proof}

\subsection{Polynomial and holomorphic functions}
An $m$-homogeneous polynomial in $n$ variables is a function $P\colon\C^n\to\C$ of the form
\[
P(z)=\sum_{\substack{\alpha\in\N_0^n\\ \alpha_1+\dots+\alpha_n=m}}c_\alpha z_1^{\alpha_1}\cdots z_n^{\alpha_n}.
\]

Given $\alpha\in\N_0^n$ we write $|\alpha|=\alpha_1+\dots+\alpha_n$ and $\Lambda(m,n)=\{\alpha\in\N_0^n:\ |\alpha|=m\}$. We also consider the set $\mathcal J(m,n)=\{\mathbf j=(j_1,\dots,j_m)\in\N^m:\ 1\le j_1\le\dots\le j_m\le n\}$. Each $\alpha\in\Lambda(m,n)$ defines
\[
\mathbf j_\alpha=(1,\stackrel{\alpha_1}{\dots},1,2,\stackrel{\alpha_2}{\dots},2,\dots,n,\stackrel{\alpha_n}{\dots},n)\in\mathcal J(m,n).
\]
Conversely, each $\mathbf j\in\mathcal J(m,n)$ defines $\alpha\in\Lambda(m,n)$ by $\alpha_k=\#\{i:\ j_i=k\}$. In this way these two index sets are bijective, and, denoting $z_1^{\alpha_1}\cdots z_n^{\alpha_n}=z^\alpha$ and $z_{j_1}\cdots z_{j_m}=z_{\mathbf j}$ we can write each homogeneous polynomial in two alternative ways
\[
P(z)=\sum_{\alpha\in\Lambda(m,n)}c_\alpha z^\alpha=\sum_{1\le j_1\le\dots\le j_m\le n}c_{j_1,\dots,j_m}z_{j_1}\cdots z_{j_m}=\sum_{\mathbf j\in\mathcal J(m,n)}c_{\mathbf j}z_{\mathbf j}.
\]
We will freely change from the $\alpha$ to the $\mathbf j$ notation whenever it is more convenient (always assuming that $\alpha$ and $\mathbf j$ are related to each other). We write
\[
|\mathbf j|=\#\big\{\mathbf i\in\N^m:\ \text{there exists a permutation }\sigma\text{ of }\{1,\dots,m\}\text{ so that }i_{\sigma(k)}=j_k\text{ for all }k\big\}.
\]
Note that if $\mathbf j$ and $\alpha$ are associated to each other, then
\[
|\mathbf j|=\frac{m!}{\alpha_1!\cdots\alpha_n!}=\frac{m!}{\alpha!}.
\]
The complete symmetric $M$-homogeneous polynomial in $k$ variables will be denoted by
\[
h_M(x_1,\dots,x_k):=\sum_{\alpha\in\Lambda(M,k)}x^\alpha=\sum_{\mathbf j\in\mathcal J(M,k)}x_{\mathbf j},
\]
with $h_0=1$. Later, it will be useful to keep in mind the formula for the generating function given by
\begin{equation}\label{eq:genfun}
\sum_{M=0}^\infty\tau^Mh_M(x_1,\dots,x_k)=\prod_{i=1}^k\frac1{1-\tau x_i}.
\end{equation}

Let $X$ be a Banach sequence space; a Reinhardt domain $\Rein\subset X$ is an open set such that $x\in\Rein$ whenever $|x|\le|y|$ for some $y\in\Rein$. Let $f\colon\Rein\to\C$ be a holomorphic function; the restrictions of $f$ to the sections $\Rein\cap\C^n$ have power series expansions whose coefficients are compatible, which allows the definition of its sequence of monomial coefficients $(c_\alpha(f))_{\alpha\in\N_0^{(\N)}}$. Given $w\in\ell_\infty$, we may consider the multiplication operator
\begin{align*}
D_w\colon X&\to X\\
x&\mapsto w\cdot x=(w_kx_k)_k.
\end{align*}
As $\Rein$ is a Reinhardt domain, it holds $D_w(\Rein)\subset\Rein$ whenever $w\in B_{\ell_\infty}$; we may then define the holomorphic function obtained by pre-composition with $D_w$ as $f_w(x):=f(w\cdot x)$, and it is easy to see that
\begin{equation}\label{eq:fw}
c_\alpha(f_w)=c_\alpha(f)w^\alpha.
\end{equation}
In a similar way, given $t\in\C$ we may define $f_t(x)=f(tx)$; its coefficients may be described in terms of the coefficients of the function $f$ in the following way $c_\alpha(f_t)=t^{|\alpha|}c_\alpha(f)$.

We write $\Pol(^mX)$ to denote the Banach space of continuous $m$-homogeneous polynomials endowed with the norm which, for an $m$-homogeneous polynomial $P$, is given by
\[
\|P\|_{\Pol(^mX)}:=\sup_{x\in B_X}|P(x)|.
\]
The Banach space of holomorphic and bounded functions over $B_X$ is denoted by $\Hi(B_X)$ and endowed with the norm defined, for $f\in\Hi(B_X)$, by
\[
\|f\|_{B_X}:=\sup_{x\in B_X}|f(x)|,
\]
and $\Hb(X)$ denotes the Fr\'echet space of entire functions of bounded type, together with the family of semi-norms
\[
\|f\|_{R\cdot B_X}:=\sup_{x\in R\cdot B_X}|f(x)|,\quad R>0.
\]
Every $f\in\Hi(tB_X)$ has a Taylor expansion in $m$-homogeneous parts, in the following way
\[
f=\sum_{m=0}^\infty P_m(f),\ \text{ where }P_m(f)\in\Pol(^mX),\ \text{for every }m\in\N_0,
\]
and, thanks to Cauchy integral formulas, $\|P_m(f)\|_{tB_X}\le\|f\|_{tB_X}$. The monomial coefficient sequences of the $m$-homogeneous parts are determined by $f$ by
\[
c_\alpha(P_m(f))=c_\alpha(f),\ \text{given }|\alpha|=m.
\]

\subsection{Basic facts concerning monomial convergence}
Here we present a series of results about sets of monomial convergence. These are mostly well-known facts; some may be folklore results that, while known to specialists, cannot be found in the literature in the form stated here.

Let $\Rein$ be a Reinhardt domain in a Banach sequence space $X$ and let $(\mathcal F,(q_n)_n)$ be a Fr\'echet space of holomorphic functions continuously included in $\Hb(\Rein)$. Then, for each $z\in\mon(\mathcal F)$, there exist $C_z>0$ and $n$ such that
\begin{equation}\label{eq:closedgraph}
\sum_{\alpha\in\N_0^{(\N)}}|c_\alpha(f)z^\alpha|\le C_zq_n(f),
\end{equation}
for every $f\in\mathcal F$. In particular, if $z\in\mon\Hb(X)$, there exists $C_z>0$, such that
\begin{equation}\label{eq:degreewise}
\sum_{|\alpha|=m}|c_\alpha(P)z^\alpha|\le C_z^m\|P\|_{\Pol(^mX)},
\end{equation}
for every $P\in\Pol(^mX)$. Also, as $f\mapsto f_t$ defines a bijection from $\Hi(tB_X)$ into $\Hi(B_X)$ and
\[
\sum_\alpha|c_\alpha(f)(tw)^\alpha|=\sum_\alpha|c_\alpha(f_t)w^\alpha|,
\]
we have the following re-scaling relation between the sets of monomial convergence:
\begin{equation}\label{eq:scaling}
\mon\Hi(tB_X)=t\cdot\mon\Hi(B_X)\qquad(t>0).
\end{equation}

The following is a simple result; we state it as a lemma for further reference and give a proof for completeness.

\begin{lemma}\label{lem:ball}
Let $X$ be a Banach sequence space with the Fatou property; then
\[
\mon\Hi(B_X)\subset\overline{B}_X.
\]
\end{lemma}

\begin{proof}
Let $z\in\mon\Hi(B_X)$ and $C_z$ be as in equation~\eqref{eq:closedgraph}. Fix $N$ and take a linear functional $\phi\in X^*$ such that $\|\phi\|=1$ and $\phi(\pi_N|z|)=\|\pi_Nz\|_X$. Consider $y_j=\phi(e_j)$ and $f(x):=\sum_{j\le N}y_jx_j=\phi(\pi_Nx)$, then $\|f\|_{B_X}\le1$. For $k\in\N$, by the multinomial formula we have $c_\alpha(f^k)=\frac{k!}{\alpha!}y^\alpha$ for $\alpha\in\Lambda(k,N)$, which implies
\[
\|\pi_Nz\|_X^k=|\phi(\pi_N|z|)|^k\le\Big(\sum_{j\le N}|y_j||z_j|\Big)^k=\sum_\alpha|c_\alpha(f^k)z^\alpha|\le C_z.
\]
Taking the limit $k\to\infty$ we obtain $\|\pi_Nz\|_X\le1$ for every $N$.
\end{proof}

The following result is probably known to specialists but, to the best of our knowledge, it does not appear anywhere as we state it. We think it gives a clear picture of the link between the sets of monomial convergence for $\Hb(X)$ and $\Hi(B_X)$ and it is very useful throughout the article.

\begin{proposition}\label{prop:union}
Given a Banach sequence space $X$,
\[
\mon\Hb(X)=\bigcup_{t>0}t\cdot\mon\Hi(B_X).
\]
In particular, if $X$ has the Fatou property it holds that $\mon\Hb(X)\subset X$.
\end{proposition}

\begin{proof}
Fix $w\in\mon\Hi(B_X)$ and consider $z=tw$ for $t>0$. Given $f\in\Hb(X)$, it holds $f_t\in\Hi(B_X)$ and $\sum_\alpha|c_\alpha(f)z^\alpha|=\sum_\alpha|c_\alpha(f_t)w^\alpha|<\infty$.

Conversely, take $z\in\mon\Hb(X)$; using the inequality in~\eqref{eq:closedgraph}, there is $C=C_z>0$ such that for every $m\in\N$ and $P\in\Pol(^mX)$ it holds
\[
\sum_{|\alpha|=m}|c_\alpha(f)z^\alpha|\le C^m\|P_m(f)\|_{B_X}
\]
Fix $\varepsilon>0$ and take $f\in\mon\Hi((C+\varepsilon)\cdot B_X)$,
\[
\sum_{m\ge1}\sum_{\Lambda(m,n)}|c_\alpha(f)z^\alpha|\le\sum_{m\ge0}C^m\|P_m(f)\|_{B_X}\le\|f\|_{(C+\varepsilon)\cdot B_X}\sum_{m\ge0}\Big(\frac C{C+\varepsilon}\Big)^m<\infty,
\]
then $z\in\mon\Hi((C+\varepsilon)B_X)$ and by equation~\eqref{eq:scaling} $t\cdot z\in\mon\Hi(B_X)$ for $t=1/(C+\varepsilon)$.
\end{proof}

As a direct consequence we get a description for $\mon\Hb(\ell_\infty)$.

\begin{corollary}\label{cor:Hb-linfty}
$\mon\Hb(\ell_\infty)=\Big\{u\in\ell_\infty:\ \sup_n\frac1{\log(n+1)}\sum_{k=1}^n(u_k^*)^2<\infty\Big\}=X_{2,2}(\Psi_2)$.
\end{corollary}

\begin{proof}
Using Proposition~\ref{prop:union}, the scaling principle in equation~\eqref{eq:scaling} and the sharp description of $\mon\Hi(B_{\ell_\infty})$ in~\eqref{eq:BDFMS} we have
\begin{align*}
\mon\Hb(\ell_\infty)&=\bigcup_{t>0}t\cdot\mon\Hi(B_{\ell_\infty})=\bigcup_{t>0}\left\{u\in t\cdot\overline{B_{\ell_\infty}}:\ \limsup_n\left(\frac1{\log n}\sum_{k\le n}(u_k^*)^2\right)^{1/2}\le t\right\}\\
&=\left\{u\in\ell_\infty:\ \limsup_n\frac1{\log n}\sum_{k\le n}(u_k^*)^2<\infty\right\}.
\end{align*}
The statement follows from the fact that
\[
\limsup_n\frac1{\log n}\sum_{k\le n}(u_k^*)^2<\infty\iff\sup_n\frac1{\log(n+1)}\sum_{k\le n}(u_k^*)^2<\infty.\qedhere
\]
\end{proof}

The following lemma is the multiplier principle from~\cite[Lemma~5.2]{BDS19}.

\begin{lemma}\label{lem:multiplier}
Let $X$ be a Banach sequence space.
\begin{enumerate}[label=\textup{(\alph*)}]
\item If $\Rein\subset X$ is a Reinhardt domain, then $\Rein\cdot\mon\Hi(B_{\ell_\infty})\subset\mon\Hi(\Rein)$.
\item $X\cdot\mon\Hb(\ell_\infty)\subset\mon\Hb(X)$.
\end{enumerate}
\end{lemma}

Combining Lemma~\ref{lem:multiplier}(a) with~\eqref{eq:BDFMS} we get, for every Banach sequence space $X$,
\begin{equation}\label{eq:BXB}
B_X\cdot\B\subset\mon\Hi(B_X).
\end{equation}
Finally, given a symmetric Banach sequence space $X$, $\Hb(X)$ and $\Hi(B_X)$ are rearranging families of holomorphic functions, that is,
\begin{equation}\label{eq:rearranging}
z\in\mon\mathcal F\iff z^*\in\mon\mathcal F,
\end{equation}
for $\mathcal F=\Hb(X)$ or $\mathcal F=\Hi(B_X)$.

\section{The spaces \texorpdfstring{$X_{p,q}(\Psi)$}{X\_\{p,q\}(Psi)} and statements of the main results}\label{sec:main}

Let us recall the definitions of $X_{p,q}(\Psi)$ and $\LL^{p,q}_\Psi$ from the introduction. A symbol is an increasing function $\Psi\colon\N\to(0,\infty)$ with $\lim_{n\to\infty}\Psi(n)=\infty$. We consider the Banach sequence space of sequences $z$ such that
\[
\|z\|_{X_{p,q}(\Psi)}:=\sup_{n\in\N}\frac{\|(z_1^*,\dots,z_n^*)\|_{\ell^n_{p,q}}}{\Psi(n)}<\infty,
\]
or equivalently,
\[
\LL^{p,q}_\Psi(z):=\limsup_{n\to\infty}\frac{\|(z_1^*,\dots,z_n^*)\|_{\ell^n_{p,q}}}{\Psi(n)}<\infty,
\]
endowed with the norm $\|z\|_{X_{p,q}(\Psi)}$, and denote it by
\begin{equation}\label{eq:Xdef}
X_{p,q}(\Psi):=\Big\{z\in\ell_\infty:\ \|z\|_{X_{p,q}(\Psi)}<\infty\Big\}=\{z\in\ell_\infty:\ \LL^{p,q}_\Psi(z)<\infty\}.
\end{equation}

Given $z\in\C^n$ we define $\|z\|_{X_{p,q}(\Psi)}$ identifying $z$ with $(z_1,\dots,z_n,0,\dots)$. The functional $\|\cdot\|_{X_{p,q}(\Psi)}$ is monotone: $|x|\le|y|$ implies $\|x\|_{X_{p,q}(\Psi)}\le\|y\|_{X_{p,q}(\Psi)}$. Using the inequality in~\eqref{eq:pointwise}, for $1\le q<\infty$,
\begin{equation}\label{eq:pointwise-X}
z_n^*\le\lambda_{p,q}\,n^{-1/p}\,\|\pi_nz^*\|_{\ell^n_{p,q}}\le\lambda_{p,q}\,\Psi(n)\,n^{-1/p}\,\|z\|_{X_{p,q}(\Psi)}\qquad(n\in\N).
\end{equation}
In particular, whenever $\Psi(n)n^{-1/p}\to0$, the fact that $\LL^{p,q}_\Psi(z)<\infty$ implies $z\in c_0$.

From this point on, we write
\[
p:=\varphi(r),\qquad q:=\varphi(s),
\]
meaning that $\frac1p=\frac12+\frac1r$ and $\frac1q=\frac12+\frac1s$. For $2<r\le\infty$ and $2\le s\le\infty$ we have $p\in(1,2]$, $q\in[1,2]$, $p'=(\frac12-\frac1r)^{-1}\in[2,\infty)$ and $q'=(\frac12-\frac1s)^{-1}\in[2,\infty]$. To simplify the notation, we will define the following set, for which most of our results hold,
\[
\Adm:=\{(r,s):\ 2<r<\infty,\ 2\le s\le\infty\}\cup\{(\infty,\infty)\}.
\]
To be more precise, all of our lower bounds hold for $(r,s)\in\Adm$, and all of our upper bounds hold for $2<r\le\infty$, $2\le s\le\infty$. For the reader's convenience, we list the constants that appear repeatedly; all of them depend only on $r$ and $s$.
\begin{center}
\begin{tabular}{lll}
\hline
Constant & role & reference\\
\hline
$\lambda=\lambda_{p,q}$ & $y_n\le\lambda n^{-1/p}\|y\|_{\ell^n_{p,q}}$ for $y$ non-increasing & Lemma~\ref{lem:fund}\\
$A_2=A_2(p,q)$ & duality constant for $\ell^n_{p,q}$ & Remark~\ref{lem:duality}\\
$E=E_{r,s}$ & $\tn{z}_{r,s}\le E\|z\|_{X_{p,q}(\Psi_2)}$ & Lemma~\ref{lem:embedding}\\
$\Gamma=\Gamma_{r,s}$ & norm of the optimal weights for a fixed scale & Lemma~\ref{lem:perscale}\\
$\Omega=\Omega_{r,s}$ & coefficient inequality constant & Theorem~\ref{thm:coef}\\
\hline
\end{tabular}
\end{center}

The following technical lemma gives a sufficient condition for the space $X_{\varphi(r),\varphi(s)}(\Psi)$ to be included in the Lorentz space $\ell_{r,s}$.

\begin{lemma}\label{lem:embedding}
Let $\Psi$ be a symbol for which there are constants $M>0$ and $0\le a<\frac12$ such that $\Psi(n)\le Mn^a$. Then $X_{\varphi(r),\varphi(s)}(\Psi)\subset\ell_{r,s}$, with $\tn{z}_{r,s}\le E\|z\|_{X_{\varphi(r),\varphi(s)}(\Psi)}$ where $E=E(r,s,M,a)>0$.
\end{lemma}

\begin{proof}
Using the inequality in~\eqref{eq:pointwise-X}, $z_n^*\le\lambda M\|z\|\,n^{a-\frac12-\frac1r}$. If $s<\infty$, it holds
\[
\|z\|^s_{r,s}\le(\lambda M\|z\|)^s\sum_{n=1}^\infty n^{-1-s(\frac12-a)}<\infty.
\]
If $s=\infty$, we have $\sup_{n\in\N}n^{1/r}z_n^*\le\lambda M\|z\|$. As $\tn{\cdot}_{r,s}$ is equivalent to $\|\cdot\|_{r,s}$, we have what we wanted to prove.
\end{proof}

\subsection{The upper estimation}
Given a symmetric Banach sequence space $X$, a positive integer $n\in\N$ and a vector $y\in\C^n$, recall from the introduction that we define
\[
N^X_n(y)=\sup\Big\{\sum_{k=1}^n|\xi_ky_k|:\ \xi\in\C^n,\ \big\|D_\xi\colon X_n\to\ell_2^n\big\|\le1\Big\},
\]
and, with this in mind, we now give a new definition
\[
\NN_X(z):=\limsup_{n\to\infty}\frac{N^X_n(\pi_nz^*)}{\sqrt{\log n}},\qquad z\in\ell_\infty.
\]
Notice that $N^X_n$ is the norm in the K\"othe dual space of the space of diagonal multipliers from $X_n$ into $\ell_2^n$, and it holds that $N^X_n(y)\le\inf\{\|W\|_{X_n}\|u\|_{\ell_2^n}:\ y=W\cdot u\}$ as
\[
\sum_{k=1}^n|\xi_ky_k|=\sum_{k=1}^n|\xi_kW_ku_k|\le\|\xi\cdot W\|_{\ell_2^n}\|u\|_{\ell_2^n}\le\|D_\xi\|\|W\|_{X_n}\|u\|_{\ell_2^n},
\]
where we used the Cauchy--Schwarz inequality and the fact that $y=W\cdot u$.

The following result gives a general upper estimation for the sets of monomial convergence of $\Hi(B_X)$ and $\Hb(X)$ for any symmetric Banach sequence space.

\begin{theorem}\label{thm:upper-general}
Let $X$ be a symmetric Banach sequence space with the Fatou property; then it holds
\[
\mon\Hi(B_X)\subset\big\{z\in\overline{B}_X:\ \NN_X(z)\le1\big\}
\]
and
\[
\mon\Hb(X)\subset\Big\{z\in X:\ \sup_{n\ge1}\frac{N^X_n(\pi_nz^*)}{\sqrt{\log(n+1)}}<\infty\Big\}.
\]
\end{theorem}

The proof of this theorem is in Section~\ref{sec:upper}. For $X=\ell_\infty$ we have that $\|D_\xi\colon\ell_\infty^n\to\ell_2^n\|=\|\xi\|_{\ell_2^n}$, then $N^X_n$ is the Euclidean norm and using Theorem~\ref{thm:upper-general} this gives the exact upper inclusion $\mon\Hi(B_{\ell_\infty})\subset\Bbar$ from~\eqref{eq:BDFMS}. For Lorentz spaces, the following holds.

\begin{lemma}\label{lem:comparison}
Let $2<r\le\infty$, $2\le s\le\infty$, $X=\ell_{r,s}$, and let $y\in[0,\infty)^n$ be a non-increasing sequence. Then
\[
\|y\|_{\ell^n_{p,q}}\le A_2(p,q)\,N^X_n(y),
\]
where $A_2(p,q)$ is as in Remark~\ref{lem:duality}. Moreover, if $(r,s)\in\Adm$, then $N^X_n(y)\le\Gamma\,\|y\|_{\ell^n_{p,q}}$, where $\Gamma=\Gamma_{p,q}$ is the constant from Lemma~\ref{lem:perscale}.
\end{lemma}

This is the main technical result of the characterization of the sets of monomial convergence that we give in this article. The first inequality is proved in Section~\ref{sec:upper}, the second one in Section~\ref{sec:lower}. Using Theorem~\ref{thm:upper-general} and Lemma~\ref{lem:comparison} we get the following result.

\begin{corollary}\label{cor:upper-lorentz}
Let $2<r\le\infty$ and $2\le s\le\infty$. Then
\begin{enumerate}[label=\textup{(\alph*)}]
\item $\mon\Hi(B_{\ell_{r,s}})\subset\big\{z\in\overline{B_{\ell_{r,s}}}:\ \NN_{\ell_{r,s}}(z)\le1\big\}\subset\big\{z\in\overline{B_{\ell_{r,s}}}:\ \LL^{p,q}_{\Psi_2}(z)\le A_2(p,q)\big\}$.
\item $\mon\Hb(\ell_{r,s})\subset X_{p,q}(\Psi_2)$.
\end{enumerate}
\end{corollary}

\subsection{Lower bounds and characterizations}
Here we summarize the lower bounds for the set of monomial convergence of $\Hb(X)$ and $\Hi(B_X)$ for $X=\ell_{r,s}$ and $(r,s)\in\Adm$. Together with the upper bounds discussed in the previous subsection we are able to give the complete characterizations for $\Hb(X)$ and the `up to constant' characterizations for $\Hi(B_X)$. The first theorem is a classical summability inequality; its proof is in Subsection~\ref{subsec:proof-coef}.

\begin{theorem}\label{thm:coef}
Let $(r,s)\in\Adm$, there is a constant $\Omega=\Omega_{r,s}>0$ depending only on $r,s$ such that, given any positive integers $m,n\in\N$, a polynomial $P\in\Pol(^m\C^n)$ and any non-increasing $z\in[0,\infty)^n$,
\[
\sum_{\alpha\in\Lambda(m,n)}|c_\alpha(P)|\,z^\alpha\le e\,m\,\big(\Omega\,\|z\|_{X_{p,q}(\Psi_2)}\big)^m\,\|P\|_{\Pol(^m\ell^n_{r,s})}.
\]
\end{theorem}

Theorem~\ref{thm:coef} will allow us to prove the following theorem which completes the picture for our main result regarding the characterization of sets of monomial convergence.

\begin{theorem}\label{thm:main}
Let $(r,s)\in\Adm$, $X=\ell_{r,s}$, and $\Gamma,\Omega>0$ the constants in Lemma~\ref{lem:perscale} and Theorem~\ref{thm:coef} respectively. Then:
\begin{enumerate}[label=\textup{(\alph*)}]
\item $\mon\Hb(X)=X_{p,q}(\Psi_2)$.
\item $\big\{z\in\C^\N:\ \|z\|_{X_{p,q}(\Psi_2)}<1/\Omega\big\}\subset\mon\Hi(B_X)$.
\item With $A_1:=1/(350\,\Gamma)$,
\[
\big\{z\in\C^\N:\ \tn{z}_{r,s}<\tfrac13,\ \LL^{p,q}_{\Psi_2}(z)<A_1\big\}\subset\mon\Hi(B_X)\subset\big\{z\in X:\ \tn{z}_{r,s}\le1,\ \NN_X(z)\le1\big\}.
\]
\end{enumerate}
\end{theorem}

Notice that, in the statement of Theorem~\ref{thm:main}, item (c) is a refinement of item (b). Using Theorem~\ref{thm:coef} we may give a simple proof of items (a) and (b); the proof of item (c) is more technically involved. Our proof of item (c) needs a series of technical lemmas from Section~\ref{sec:lower} and it can be found in Subsection~\ref{subsec:proof-main}. The following is a proof of items (a) and (b) of Theorem~\ref{thm:main}.

\begin{proof}[Proof of items \textup{(a)} and \textup{(b)} in Theorem~\ref{thm:main}]
Using the equivalence in~\eqref{eq:rearranging} it will be enough in every item in the statement of the theorem to consider $z=z^*$ or, in other words, to be non-increasing.

(b) Let $z\in\C^\N$ be non-increasing with $\|z\|_{X_{p,q}(\Psi_2)}<1/\Omega$. By Theorem~\ref{thm:coef}, for $f\in\Hi(B_X)$ we get
\[
\sum_\alpha|c_\alpha(f)z^\alpha|\le\Big(1+\sum_{m\ge1}e\,m\,\big(\Omega\|z\|_{X_{p,q}(\Psi_2)}\big)^m\Big)\|f\|_{B_X}<\infty.
\]

(a) The inclusion $\mon\Hb(X)\subset X_{p,q}(\Psi_2)$ is given by Corollary~\ref{cor:upper-lorentz}. On the other hand, if $z\in X_{p,q}(\Psi_2)$, then $\|z/t\|_{X_{p,q}(\Psi_2)}<1/\Omega$ for $t>0$ large enough, which means that $z\in t\mon\Hi(B_X)$; by Proposition~\ref{prop:union} we have $z\in\mon\Hb(X)$.
\end{proof}

It is important to note that Theorem~\ref{thmA} follows directly from Theorem~\ref{thm:main} together with Corollary~\ref{cor:upper-lorentz}.

Observe that in~\cite{Man19}, the author gave the lower inclusion $X_{p,q}(\Psi)\subset\mon\Hb(\ell_{r,s})$ for $s>2$, with $\Psi(n)=\log(n+1)^{\frac12-\delta}$ where $\frac1s<\delta<\frac12$. This is done by considering a factorization with only one weight $W$ for all homogeneity degrees at once. That lower bound is sharpened here by replacing $\Psi$ by $\Psi_2$; this can be done because Theorem~\ref{thm:coef} improves the argument by allowing $\delta=0$, which is optimal by Corollary~\ref{cor:upper-lorentz}. The improvement comes from considering a family of weights that strongly depend on the homogeneity degree but in such a way that they can be glued together in a suitable way. Theorem~\ref{thm:product}(b) shows that no single weight considered for all homogeneity degrees at once can achieve this.

\begin{remark}\label{rem:thirds}
The threshold $\frac13$ in (c) can be replaced by any $a<\frac12$, with $A_1$ changing depending on $a$. The restriction $a<\frac12$ comes from the factor $2^{\frac{m-1}2}$ in the inequality~\eqref{eq:BDFMS-lemma} below. On the other hand, the upper and lower inclusions in (c) have the same structure: a condition in the norm of an element $z$ in $\ell_{r,s}$, which depends only on finite coordinates of $z$ in the case $\LL^{p,q}_{\Psi_2}(z)<\infty$, and a condition in the tail of $z$.
\end{remark}

The description of $\mon\Hb(\ell_r)$ for $2<r<\infty$ in the next result, which is obtained as a corollary, was obtained independently in~\cite{Wan26}; the main difference is that the author of~\cite{Wan26} does not consider the family $\Hi(B_{\ell_r})$ but the whole family of holomorphic functions on $B_{\ell_r}$. Our techniques are different and can be used to obtain the general result for $(r,s)\in\Adm$ while the techniques in~\cite{Wan26} can't; at least, this is not done there, and it is not clear to the author of the present article how to do it.

\begin{corollary}\label{cor:lr}
Let $2<r<\infty$ and $p=\varphi(r)=\frac{2r}{r+2}$, then
\[
\mon\Hb(\ell_r)=X_{p,p}(\Psi_2)=\Big\{z:\ \sup_n\frac{\big(\sum_{k\le n}(z_k^*)^p\big)^{1/p}}{\sqrt{\log(n+1)}}<\infty\Big\},
\]
and there are constants $A_1,A_2>0$ such that
\[
\big\{z:\ \|z\|_{\ell_r}<\tfrac13,\ \LL^{p,p}_{\Psi_2}(z)<A_1\big\}\subset\mon\Hi(B_{\ell_r})\subset\big\{z:\ \|z\|_{\ell_r}\le1,\ \LL^{p,p}_{\Psi_2}(z)\le A_2\big\}.
\]
In particular:
\begin{enumerate}[label=\textup{(\alph*)}]
\item any $z$ with $\|z\|_{\ell_r}<\frac13$ and $\big(\sum_{k\le n}(z_k^*)^p\big)^{1/p}=o\big(\sqrt{\log n}\big)$ belongs to $\mon\Hi(B_{\ell_r})$; in particular, $\frac13B_{\ell_r}\cap\ell_{\varphi(r)}\subset\mon\Hi(B_{\ell_r})$;
\item every $z\in\mon\Hi(B_{\ell_r})$ satisfies $z_n^*\le C'\log(n+1)^{1/2}n^{-\frac12-\frac1r}$ for some constant $C'>0$ depending on $z$, and hence $z\in\ell_{\varphi(r)+\varepsilon}$ for every $\varepsilon>0$;
\item $\big(k^{-\frac12-\frac1r}\log(k+1)^{-\beta}\big)_k\in\mon\Hb(\ell_r)$ if and only if $\beta\ge\frac1r$.
\end{enumerate}
\end{corollary}

An interesting by-product of Corollary~\ref{cor:lr} together with~\cite[Corollary~5.11]{Wan26} and~\cite[Theorem~5.1]{GMMSP21} is that
\[
\mon H(B_{\ell_r})\subsetneq\mon\Hi(B_{\ell_r}),
\]
for every $1<r<\infty$, where $H(B_{\ell_r})$ is the family of all holomorphic functions in $B_{\ell_r}$. Items (a) and (b) contain the estimates from~\cite[Example~4.9]{DMP09} (up to a constant in (a)). Item (a) also follows, with $B_{\ell_r}$ instead of $\frac13B_{\ell_r}$, from~\cite[Corollary~5.11]{Wan26}, since $\mon H(B_{\ell_r})\subset\mon\Hi(B_{\ell_r})$. Corollary~\ref{cor:lr} clearly implies Theorem~\ref{thmB}.

The following theorem has two items. The characterization of $\mon\Hb(\ell_{r,\infty})$ given in item (a) is~\cite[Corollary~6.3.3]{Man19}; the way we write it here shows a factorization theorem of the form
\[
\mon\Hb(X)=X\cdot\mon\Hb(\ell_\infty),
\]
for $X=\ell_{r,\infty}$ with $2<r\le\infty$. Item (b) implies that this factorization doesn't hold for the rest of the Lorentz spaces $\ell_{r,s}$ with $2\le s<\infty$ and $2<r<\infty$.

\begin{theorem}\label{thm:product}
Let $2<r\le\infty$.
\begin{enumerate}[label=\textup{(\alph*)}]
\item $\mon\Hb(\ell_{r,\infty})=\ell_{r,\infty}\cdot X_{2,2}(\Psi_2)=\ell_{r,\infty}\cdot\mon\Hb(\ell_\infty)=X_{p,2}(\Psi_2)$. Moreover, with $w_k=k^{-1/r}$ and $A:=\sqrt{1+\lambda_{p,2}^2}\,\tn{w}_{r,\infty}$,
\[
\big\{z:\ \tn{z}_{r,\infty}+A\,\LL^{p,2}_{\Psi_2}(z)<1\big\}\subset B_{\ell_{r,\infty}}\cdot\B\subset\mon\Hi(B_{\ell_{r,\infty}}).
\]
\item For $2\le s<\infty$, the sequence $z_k=k^{-1/p}\log(k+1)^{-1/s}$ belongs to $X_{p,q}(\Psi_2)$ but not to $\ell_{r,s}\cdot X_{2,2}(\Psi_2)$. Consequently, if $r<\infty$,
\[
\ell_{r,s}\cdot\mon\Hb(\ell_\infty)\subsetneq\mon\Hb(\ell_{r,s}).
\]
\end{enumerate}
\end{theorem}

Theorem~\ref{thmC} is contained in Theorem~\ref{thm:product}; one only needs to notice that $\|\pi_nz^*\|^2_{\ell^n_{\varphi(r),2}}=\sum_{k\le n}k^{2/r}(z_k^*)^2$.

\section{The upper inclusion}\label{sec:upper}

We obtain the upper inclusion using random polynomials with small sup-norm. This idea can be traced back to Boas~\cite{Boa00}, who adapted the Kahane--Salem--Zygmund theorem about random trigonometric polynomials to the context of polynomials defined in the balls of $\ell_p^n$ spaces. We use the following precise version, due to Bayart~\cite[Corollary~3.2]{Bay12}, in the way it is stated in~\cite[(8)]{GMM20a} (see also~\cite{BDS19} and~\cite[(2.20)]{Man19}).

\begin{theorem}[Bayart]\label{thm:bayart}
There exists a universal constant $C_B\ge1$ such that for every $n\ge1$ and $m\ge2$ there are signs $(\varepsilon_\alpha)_{\alpha\in\Lambda(m,n)}\subset\{-1,1\}$ such that
\[
\sup_{u\in B_{\ell_2^n}}\Big|\sum_{\alpha\in\Lambda(m,n)}\varepsilon_\alpha\frac{m!}{\alpha!}u^\alpha\Big|\le C_B\big(n\,m!\log m\big)^{1/2}.
\]
\end{theorem}

Now we are ready to prove Theorem~\ref{thm:upper-general}, but before doing so let us explain the idea of the proof. Given $D_\xi\colon X\to\ell_2$ a diagonal operator of norm less than or equal to $1$ and $P$ as in Theorem~\ref{thm:bayart}, then the polynomial $P\circ D_\xi$ has a small sup norm in $B_X$, while its monomial coefficients have constant absolute value up to the weights given by $\xi^\alpha$; in this way the monomial expansion for $P\circ D_\xi$ in $|z|$ is exactly $(\sum_k\xi_k|z_k|)^m$. Taking the $m$-th root with $m\approx\log n$ we get $\sum_k\xi_k|z_k|\lesssim\sqrt{\log n}$, and the supremum over all admissible $\xi$ is precisely $N^X_n$. We will concentrate the recently explained path in one technical lemma.

Let $X$ be a Banach sequence space with the Fatou property; given $z\in\mon\Hi(B_X)$, it holds that
\begin{equation}\label{eq:Nstar}
N^X_n(z)\le N^X_n(z^*)=\sup\Big\{\sum_{k=1}^n\xi_kz_k^*:\ \xi\in[0,\infty)^n,\ \|D_\xi\colon X_n\to\ell_2^n\|\le1\Big\}.
\end{equation}

\begin{lemma}\label{lem:upper-key}
Given $X$ a Banach sequence space with the Fatou property and $z\in\mon\Hi(B_X)$ then
\[
\NN_X(z)\le\limsup_{n\to\infty}\frac{N^X_n(\pi_n(z^*))}{\sqrt{\log(n)}}\le1.
\]
\end{lemma}

\begin{proof}
As $X$ has the Fatou property, by Lemma~\ref{lem:ball} we have $z\in\overline{B}_X$; by the bound in~\eqref{eq:Nstar} we may consider $z=z^*$ without loss of generality. Let us fix $n\ge8$ and take $m:=\lfloor\log n\rfloor\ge2$. Given $\xi\in[0,\infty)^n$ such that $\|D_\xi\colon X_n\to\ell_2^n\|\le1$, if $P(u)=\sum_\alpha\varepsilon_\alpha\frac{m!}{\alpha!}u^\alpha$ is the polynomial given by Theorem~\ref{thm:bayart} and we consider $P_\xi:=P\circ D_\xi$, then $g=P_\xi\circ\pi_n\in\Pol(^mX)$ (where $\pi_n\colon X\to X_n$ is the projection) and
\[
\begin{cases}
\|g\|_{B_X}\le\|P\|_{\Pol(^m\ell_2^n)}\le C_B\sqrt{n\log(m)m!},\\[2pt]
c_\alpha(g)=\varepsilon_\alpha\xi^\alpha\frac{m!}{\alpha!},\qquad\text{for every }\alpha\in\Lambda(m,n),
\end{cases}
\]
where the second identity follows from the formula given in~\eqref{eq:fw}. Using the multinomial formula we have
\[
\Big(\sum_{k\le n}\xi_k|z_k|\Big)^m=\sum_\alpha|c_\alpha(g)z^\alpha|\le C_z\|g\|_{B_X}\le C_zC_B\sqrt{n\log m}\,(m!)^{1/2}.
\]
Now by Stirling's formula it holds $m!\le e\sqrt m\,(m/e)^m$, and then, taking the supremum over all such $\xi$,
\[
N^X_n(z^*)\le(C_zC_B)^{\frac1m}\,\big(e\sqrt m\log m\big)^{\frac1{2m}}\,n^{\frac1{2m}}\,\Big(\frac me\Big)^{1/2}.
\]
Taking the limit $n\to\infty$, the first two factors go to $1$, $n^{1/(2m)}=\exp\big(\frac{\log n}{2\lfloor\log n\rfloor}\big)\to e^{1/2}$, and $(m/e)^{1/2}\le(\log n)^{1/2}e^{-1/2}$.
\end{proof}

\begin{proof}[Proof of Theorem~\ref{thm:upper-general}]
Lemma~\ref{lem:upper-key} gives the first inclusion in the statement of the theorem. To prove the statement for $\mon\Hb(X)$, recall that, from Proposition~\ref{prop:union}, we have
\[
\mon\Hb(X)\subset\bigcup_{t>0}t\cdot\{z\in\overline{B_X}:\ \NN_X(z)\le1\},
\]
then given $z\in\mon\Hb(X)$ we have that $z\in X$ and there is $t>0$ such that
\[
\limsup_{n\to\infty}\frac{N^X_n(\pi_n(z^*))}{\sqrt{\log(n)}}\le t\ \text{ and }\ \|z\|_X\le t,
\]
then $z\in X$ and $\displaystyle\sup_{n\ge1}\frac{N^X_n(\pi_nz^*)}{\sqrt{\log(n+1)}}<\infty$, as we wanted to show.
\end{proof}

The following lemma is a well-known result; we prove it for the sake of completeness.

\begin{lemma}\label{lem:holder-lorentz}
Let $2<r\le\infty$ and $2\le s\le\infty$, given $\xi\in\ell_\infty$ and $x\in\ell_{r,s}$, we have
\[
\Big(\sum_k|\xi_kx_k|^2\Big)^{1/2}\le\|\xi\|_{p',q'}\,\|x\|_{r,s}\le\|\xi\|_{p',q'}\,\tn{x}_{r,s}.
\]
\end{lemma}

\begin{proof}
By the Hardy--Littlewood inequality we have $\sum_k|\xi_kx_k|^2\le\sum_k(\xi_k^*)^2(x_k^*)^2$. Given $2<s<\infty$, we may write $(\xi_k^*x_k^*)^2=\big(k^{\frac2r-\frac2s}(x_k^*)^2\big)\big(k^{\frac2s-\frac2r}(\xi_k^*)^2\big)$ and apply H\"older's inequality with exponents $\frac s2$ and $\frac s{s-2}=\frac{q'}2$:
\[
\sum_k(\xi_k^*x_k^*)^2\le\Big(\sum_k\big(k^{\frac1r-\frac1s}x_k^*\big)^s\Big)^{2/s}\Big(\sum_k\big(k^{\frac1s-\frac1r}\xi_k^*\big)^{q'}\Big)^{2/q'}=\|x\|^2_{r,s}\|\xi\|^2_{p',q'},
\]
using the fact that $\frac1{p'}-\frac1{q'}=\frac1s-\frac1r$. The cases where $s=2$ ($q'=\infty$) and $s=\infty$ ($q'=2$) can be proved in an analogous way, taking a supremum in the corresponding factor.
\end{proof}

\begin{proof}[Proof of the first inequality in Lemma~\ref{lem:comparison}]
Let $\xi\in[0,\infty)^n$ be such that $\|\xi\|_{\ell^n_{p',q'}}\le1$. By Lemma~\ref{lem:holder-lorentz} it satisfies $\|D_\xi\colon X_n\to\ell_2^n\|\le1$. Therefore, the supremum in Remark~\ref{lem:duality} is bounded by $N^X_n(y)$ and we have $\|y\|_{\ell^n_{p,q}}\le A_2N^X_n(y)$.
\end{proof}

\begin{remark}\label{rem:upper}
The degree $m=\lfloor\log n\rfloor$ is the optimal choice in the proof of Lemma~\ref{lem:upper-key}. For $X=\ell_r$ when $1\le r\le2$ it holds that $N^X_n=\|\cdot\|_{\ell_1^n}$, and Theorem~\ref{thm:upper-general} is weaker than~\eqref{eq:GMMSP}; for those spaces, the random polynomials over the space $\ell_r^n$ itself, instead of those over $\ell_2^n$, give the correct characterization (see~\cite{GMMSP21}). In~\cite{Man19}, the upper inclusion for $\Hb(\ell_{r,s})$ is obtained through a closed graph argument for an auxiliary operator; our argument in this article is more direct and gives an upper inclusion for $\mon\Hi(B_X)$ together with an explicit constant.
\end{remark}

\section{The lower inclusion: multiscale factorization}\label{sec:lower}

Throughout this section we will consider $(r,s)\in\Adm$, $p=\varphi(r)$, $q=\varphi(s)$ and $X=\ell_{r,s}$; also, $\lambda=\lambda_{p,q}$ will be the constant appearing in Lemma~\ref{lem:fund}.

The entire section revolves around a single idea. To get a good enough bound for $\sum_\alpha|c_\alpha(P)|z^\alpha$ we write $z=W\cdot u$ with $W$ inside a fixed multiple of $B_X$ and $u$ small enough to use a purely combinatorial inequality as the authors of~\cite{BDFMS17} do for polynomials over $\ell_\infty^n$, not taking $X$ into account at all. By Theorem~\ref{thmC}, no single weight $W$ can fulfill this role for all the scales simultaneously when $s<\infty$; but an $m$-homogeneous polynomial only ``feels'' the coordinates up to a scale $K\approx e^{Cm}$, beyond which $z$ is already too small to matter. So we build $W$ by gluing, along a ladder of scales $K_0<K_1<K_2<\cdots$ whose logarithms grow geometrically, the optimal weight for each scale separately (Subsection~\ref{subsec:perscale}), damping each successive piece just enough to keep the total norm of $W$ bounded (Subsection~\ref{subsec:multiscale}). The bridge between both ingredients is an elementary, purely combinatorial fact (Subsection~\ref{subsec:reduction}): once we know how fast the partial sums of $u_i^2$ grow, the price paid in degree $m$ is, up to a constant depending only on $r,s$, that growth rate raised to the $m$-th power. The last two subsections assemble these three ingredients to prove Theorem~\ref{thm:coef} and item (c) of Theorem~\ref{thm:main}. For $0\le y\in\C^K$ and a weight $V\in[0,\infty)^K$ we use the convention $y_i/V_i:=0$ whenever $y_i=0$.

\subsection{Optimal factorization at a fixed scale}\label{subsec:perscale}
The guiding idea behind the following argument will be the elementary H\"older inequality $\|Wu\|_{p,q}\lesssim\|W\|_{r,s}\|u\|_2$, which holds because $\frac1p=\frac12+\frac1r$ and $\frac1q=\frac12+\frac1s$ (this is the case $K=n$ of Lemma~\ref{lem:comparison}, proved below). Lemma~\ref{lem:perscale} looks for an optimal weight in the inequality: given $y$, we find the weight $V$ minimizing $\|y/V\|_2$ given the restriction $\|V\|_{r,s}\le1$. The Lagrange condition for this problem, $\partial_{V_i}\big[(y_i/V_i)^2-\mu\,i^{s/r-1}V_i^s\big]=0$, gives $V_i^{s+2}\propto y_i^2\,i^{1-s/r}$, which is exactly the exponent appearing below; by the equality case in H\"older's inequality, the minimum value attained is precisely $\|y\|_{p,q}$. We record this, together with a pointwise inequality and a bound on $\tn{V}_{r,s}$, in the next lemma. For clarity in the statement of the lemma, it will be convenient to bear in mind that, for fixed $(r,s)\in\Adm$ and given a positive integer $K\in\N$ and a non-increasing vector $y\in[0,\infty)^K$ such that $y\ne0$ we consider $V=V[y]\in[0,\infty)^K$ a weight with coordinates defined as follows
\begin{equation}\label{eq:Vdef}
V_i:=\|y\|_{\ell^K_{p,q}}^{-q/s}\,y_i^{\frac2{s+2}}\,i^{\frac{1-s/r}{s+2}}\quad\text{if }s<\infty,\qquad V_i:=i^{-1/r}\quad\text{if }s=\infty,
\end{equation}
and we write $x_i:=(y_i/V_i)^2$ for $1\le i\le K$.

\begin{lemma}\label{lem:perscale}
For fixed $(r,s)\in\Adm$ there is a constant $\Gamma=\Gamma_{r,s}\ge1$ such that, given a positive integer $K\in\N$ and a non-increasing vector $y\in[0,\infty)^K$ with $y\ne0$, it holds
\begin{enumerate}[label=\textup{(\alph*)}]
\item $x_i=\|y\|^{2q/s}_{\ell^K_{p,q}}\,i^{\frac qp-1}y_i^q$, and $\sum_{i\le k}x_i\le\|y\|^2_{\ell^K_{p,q}}$ for every $k\le K$;
\item $x_i\le\lambda^q\,\|y\|^2_{\ell^K_{p,q}}/i$ for every $i\le K$;
\item $\tn{V}_{r,s}\le\Gamma$.
\end{enumerate}
The weight $V=V[y]$ is the one defined in~\eqref{eq:Vdef}.
\end{lemma}

\begin{proof}
To simplify the notation let us write $\|y\|=\|y\|_{\ell^K_{p,q}}$, $\kappa:=\|y\|^{-q/s}$, $a:=\frac2{s+2}$ and $b:=\frac{1-s/r}{s+2}$ (for $s=\infty$ this reads $\kappa=1$, $a=0$, $b=-\frac1r$). We will use the following identities
\begin{equation}\label{eq:exponents}
2-2a=q,\qquad-2b=\frac qp-1,\qquad\frac{2q}s+q=2,\qquad sa=q,\qquad\frac sr-1+sb=\frac qp-1,
\end{equation}
of which the last two are only used for $s<\infty$; these are obtained from $\frac1p=\frac12+\frac1r$, $\frac1q=\frac12+\frac1s$ by direct computation.

(a) It is easy to see that $(y_i/V_i)^2=\|y\|^{2q/s}_{\ell^K_{p,q}}\,i^{\frac qp-1}y_i^q$. Using the definitions and the identities in~\eqref{eq:exponents} we have
\[
\begin{cases}
\displaystyle x_i=\kappa^{-2}y_i^{2-2a}i^{-2b}=\|y\|^{2q/s}i^{\frac qp-1}y_i^q\\[6pt]
\displaystyle\sum_{i=1}^kx_i=\|y\|^{2q/s}\|\pi_ky\|^q_{\ell^k_{p,q}}\le\|y\|^{2q/s+q}=\|y\|^2
\end{cases}
\]

(b) Using what we have from item (a) plus the bound given in~\eqref{eq:pointwise} it holds
\[
i^{\frac qp-1}y_i^q\le\lambda^q\|\pi_iy\|^q/i\le\lambda^q\|y\|^q/i,
\]
now multiplying by $\|y\|^{2q/s}$ and using~\eqref{eq:exponents} we may rewrite the right-hand side of the previous inequality as $\lambda^q\|y\|^2/i$.

(c) The weight $V_i\propto y_i^ai^b$ is a product of the non-increasing factor $y_i^a$ (as $a>0$ and $y$ is non-increasing) and the factor $i^b$; whether $V$ itself is non-increasing or not depends only on the sign of $b$; we will then split the argument depending on this sign. Before that, let us discuss some trivial cases: if $s=\infty$, then $\tn{V}_{r,\infty}\le r'$ for $r<\infty$, as $\sum_{k\le n}k^{-1/r}\le r'n^{1-1/r}$, and $\tn{V}_{\infty,\infty}=1$. Let $s<\infty$ (and therefore $r<\infty$). Using~\eqref{eq:exponents}, we have
\begin{equation}\label{eq:normV}
\sum_{i\le K}i^{\frac sr-1}V_i^s=\kappa^s\sum_{i\le K}i^{\frac qp-1}y_i^q=\kappa^s\|y\|^q=1.
\end{equation}

If $s\ge r$, then $b\le0$ and $V$ is non-increasing; thus, using equation~\eqref{eq:normV}, we have
\[
\|V\|_{r,s}=\Big(\sum_{i=1}^Ki^{\frac sr-1}(V_i^*)^s\Big)^{1/s}=\Big(\sum_{i=1}^Ki^{\frac sr-1}V_i^s\Big)^{1/s}=1,
\]
and therefore $\tn{V}_{r,s}\le c_{r,s}$.

Given $2\le s<r$, we have $b>0$ and $\tn{\cdot}_{r,s}=\|\cdot\|_{r,s}$; in this case $V$ is not necessarily non-increasing. We may consider $\widetilde V_i:=\max_{j\ge i}V_j$, then $\widetilde V$ is non-increasing and $\widetilde V\ge V$, therefore $V^*\le\widetilde V$. Notice that given $j\in[2^t,2^{t+1})$ it holds
\[
V_j\le\kappa y_{2^t}^a2^{(t+1)b}=2^b\beta_t,\ \text{ where }\beta_t:=\kappa\,y_{2^t}^a\,2^{tb},
\]
which implies
\[
\widetilde V_i\le2^b\max_{t\ge l}\beta_t,\ \text{ for }l\text{ such that }i\in[2^l,2^{l+1}).
\]
On the other hand, using the fact that $i^{s/r-1}$ is non-increasing, we have
\[
\sum_{i=2^t}^{2^{t+1}-1}i^{\frac sr-1}\le2^t(2^t)^{\frac sr-1}=2^{\frac{ts}r}.
\]
We then have the following bound
\[
\|V\|^s_{r,s}\le\sum_ii^{\frac sr-1}\widetilde V_i^s\le2^{bs}\sum_{l\ge0}2^{ls/r}\sum_{t\ge l}\beta_t^s=2^{bs}\sum_{t\ge0}\beta_t^s\sum_{l\le t}2^{ls/r}\le\frac{2^{bs}}{1-2^{-s/r}}\sum_{t\ge0}2^{ts/r}\beta_t^s.
\]
Again using the identities in~\eqref{eq:exponents}, it is not hard to see that $2^{ts/r}\beta_t^s=\kappa^sy_{2^t}^q2^{tq/p}$. Given $t\ge1$, as $y_i\ge y_{2^t}$ for $i\le2^t$ and $|\frac qp-1|<1$, we obtain $\sum_{2^{t-1}<i\le2^t}i^{\frac qp-1}y_i^q\ge\frac14y_{2^t}^q2^{tq/p}$, while $2^0\beta_0^s=\kappa^sy_1^q$. Finally, by equation~\eqref{eq:normV} we conclude $\sum_t2^{ts/r}\beta_t^s\le5$, so that $\|V\|^s_{r,s}\le5\cdot2^{bs}/(1-2^{-s/r})$. That constant depends only on $r,s$.
\end{proof}

In the case $s=r$ the weights fulfill the condition $V\propto y^{2/(r+2)}$ and $u=y/V\propto y^{r/(r+2)}$; these exponents are the same as the ones used in the factorization given in~\cite[Section~4.4]{GMM20a} to compute the mixed Bohr radius $K(B_{\ell_r^n},B_{\ell_q^n})$.

Now we are ready to finish the proof of Lemma~\ref{lem:comparison} using our previous technical result.

\begin{proof}[Proof of the second inequality in Lemma~\ref{lem:comparison}]
Given a non-increasing vector with $n$ coordinates $y\ne0$, consider $u=y/V$ where $V=V[y]$ and let $\xi$ be an $n$-coordinate vector such that $\|D_\xi\colon\ell^n_{r,s}\to\ell_2^n\|\le1$. Using the Cauchy--Schwarz inequality and Lemma~\ref{lem:perscale}, we have
\[
\sum_k|\xi_ky_k|=\sum_k|\xi_kV_k|u_k\le\|D_\xi V\|_{\ell_2}\|u\|_{\ell_2}\le\tn{V}_{\ell^n_{r,s}}\,\|y\|_{\ell^n_{p,q}}\le\Gamma\|y\|_{\ell^n_{p,q}}.
\]
Then, taking the supremum over all possible $\xi$ such that $\|D_\xi\|\le1$ it follows $N^{\ell_{r,s}}_n(y)\le\Gamma\|y\|_{\ell^n_{p,q}}$.
\end{proof}

Lemma~\ref{lem:perscale} and Lemma~\ref{lem:comparison} together imply that, uniformly in $K$, the quasi-norm of $\ell^K_{p,q}$ is equivalent, over non-increasing vectors, to $\inf\{\tn{W}_{\ell^K_{r,s}}\|u\|_{\ell_2^K}:\ y=W\cdot u\}$: this gives a Lozanovskii-type factorization $\ell^K_{p,q}=\ell^K_{r,s}\odot\ell^K_2$ (see~\cite{Loz73} for the classical factorization theorem $X\cdot X'=L_1$, and~\cite{KLM14,Cab17} for pointwise products of Banach function spaces and their factorization, in particular for Lorentz spaces). Therefore, $z\in X_{p,q}(\Psi_2)$ if and only if for every scale $K$ there is a weight $W^{(K)}$ in a fixed multiple of $B_X$ such that $\sum_{i\le K}(z_i^*/W^{(K)}_i)^2\lesssim\log(K+1)$, whereas $z\in X\cdot X_{2,2}(\Psi_2)$ essentially requires a \emph{single} weight for all scales. Theorem~\ref{thm:product} shows that the two conditions are different when $s<\infty$.

\subsection{Reduction to polynomials over \texorpdfstring{$\ell_\infty^n$}{l\_infty\^{}n}}\label{subsec:reduction}
The results in this subsection are not specific to $\ell_{r,s}$; they are purely combinatorial, expressed entirely in terms of a weight $W$ and the resulting ratio $u=z/W$ between the coefficients of a polynomial and the magnitude of $u$. We will use an inequality given in~\cite[Lemma~2.6]{BDFMS17} (see also~\cite[Theorem~2.1.9]{Man19}), which bounds the coefficients of an $m$-homogeneous polynomial on $\ell_\infty^n$, grouped by their last index, in the $\ell_2$ norm. More explicitly, given any $Q\in\Pol(^m\C^n)$,
\begin{equation}\label{eq:BDFMS-lemma}
\sum_{k=1}^n\Big(\sum_{\mathbf j\in\mathcal J(m-1,k)}|c_{(\mathbf j,k)}(Q)|^2\Big)^{1/2}\le e\,m\,2^{\frac{m-1}2}\,\|Q\|_{\Pol(^m\ell_\infty^n)}.
\end{equation}

\begin{lemma}\label{lem:reduction}
Let $P\in\Pol(^m\C^n)$, $z,W\in[0,\infty)^n$ such that $W_i>0$ whenever $z_i>0$. Consider $x\in[0,\infty)^n$ with coordinates defined as
\[
x_i:=\begin{cases}(z_i/W_i)^2&\text{if }z_i\ne0,\\ 0&\text{if }z_i=0.\end{cases}
\]
Then the following inequality holds:
\[
\sum_{\alpha\in\Lambda(m,n)}|c_\alpha(P)|z^\alpha\le e\,m\,\Big(2^{m-1}\max_{1\le k\le n}x_k\,h_{m-1}(x_1,\dots,x_k)\Big)^{1/2}\sup_{y\in B_{\ell_\infty^n}}|P(W\cdot y)|.
\]
\end{lemma}

\begin{proof}
Given $z,W,x\in[0,\infty)^n$ as in the statement of the lemma consider $u=\sqrt x$, that is,
\[
u_i:=\begin{cases}z_i/W_i&\text{if }z_i\ne0,\\ 0&\text{if }z_i=0,\end{cases}
\]
using the formula in~\eqref{eq:fw} we have
\[
c_\alpha(P)z^\alpha=c_\alpha(P_W)u^\alpha,
\]
where $P_W(z)=P(W\cdot z)$. Using the Cauchy--Schwarz inequality in the following inner sum over the index set $\mathcal J(m-1,k)$, we have
\begin{align*}
\sum_{\mathbf j\in\mathcal J(m,n)}|c_{\mathbf j}(P)|z_{\mathbf j}&=\sum_{\mathbf j\in\mathcal J(m,n)}|c_{\mathbf j}(P_W)|u_{\mathbf j}=\sum_{k=1}^n\sum_{\mathbf j'\in\mathcal J(m-1,k)}|c_{(\mathbf j',k)}(P_W)|u_{\mathbf j'}u_k\\
&\le\max_{k\le n}\Big(u_k\Big(\sum_{\mathbf j'\in\mathcal J(m-1,k)}u_{\mathbf j'}^2\Big)^{\frac12}\Big)\sum_{k=1}^n\Big(\sum_{\mathbf j'\in\mathcal J(m-1,k)}|c_{(\mathbf j',k)}(P_W)|^2\Big)^{\frac12}.
\end{align*}
Notice that the inner sum $\sum_{\mathbf j'\in\mathcal J(m-1,k)}u_{\mathbf j'}^2$ is, by the multinomial expansion, exactly the complete symmetric polynomial $h_{m-1}(x_1,\dots,x_k)$; the statement follows then by the inequality in~\eqref{eq:BDFMS-lemma}.
\end{proof}

The following technical result isolates a bound that will be useful in the future for the value of the complete symmetric polynomial, given that the variable at which it is evaluated is sufficiently small.

\begin{lemma}\label{lem:h}
Given $M,k\in\N$, $x\in[0,\infty)^k$ and $\tau>0$ such that $\tau\max\limits_{1\le i\le k}x_i\le\dfrac12$, then
\[
h_M(x_1,\dots,x_k)\le\tau^{-M}\,4^{\tau\sum_{i=1}^kx_i}.
\]
\end{lemma}

\begin{proof}
Using the generating function identity in equation~\eqref{eq:genfun} and the fact that, for $0\le y\le\frac12$, it holds $\frac1{1-y}\le4^y$, we obtain
\[
\tau^Mh_M(x)\le\prod_{i=1}^k\frac1{1-\tau x_i}\le\prod_{i=1}^k4^{\tau x_i}=4^{\tau\sum_{i=1}^kx_i}.\qedhere
\]
\end{proof}

Henceforth, we will use Lemma~\ref{lem:reduction} and Lemma~\ref{lem:h} with the following idea in mind: whenever $S_k:=\sum_{i\le k}x_i\le B$ for every $k$ in a certain range, we may pick $\tau\asymp1/B$ such that $\tau\max_ix_i\le\frac12$ and $\tau S_k=O(1)$. In such a situation, Lemma~\ref{lem:h} implies $h_{m-1}(x_1,\dots,x_k)\lesssim_{C^m}B^{m-1}$. The rest of the work will be to fit the pieces to find, for every degree $m$, a weight $W$ for which we can take $B$ independently from $n$.

\subsection{Multiscale weights}\label{subsec:multiscale}
In this section we focus on how to glue the weights that Lemma~\ref{lem:perscale} produces, for a single scale, along an increasing sequence of scales $K_0<K_1<K_2<\cdots$. We will use, for the block $(K_{j-1},K_j]$, the weight $V^{(K_j)}$, which is optimal for the truncation $\pi_{K_j}y$, dampened by a factor $\theta_j\downarrow0$. Damping via $\theta_j$ has two consequences, which we track separately throughout:
\begin{itemize}
\item Replacing $V^{(K_j)}$ by $\theta_j\cdot V^{(K_j)}$ multiplies $x$ by $\theta_j^{-2}$: $\Big(\dfrac y{\theta_jV^{(K_j)}}\Big)^2=\theta_j^{-2}\Big(\dfrac y{V^{(K_j)}}\Big)^2$.
\item Using $\theta_j\,\tn{V^{(K_j)}}\le\theta_j\Gamma$ and the triangle inequality, we see that $(\theta_j)$ only needs to be summable for our purpose.
\end{itemize}
Any summable sequence $(\theta_j)$ such that $\theta_j^{-2}$ grows at most exponentially in $j$ will be good for our argument. We now fix a concrete and convenient choice $\theta_j:=2^{-j/4}$, along with scales in which the logarithm doubles at each step:
\begin{equation}\label{eq:Kj}
K_j=K_j(m):=\big\lfloor e^{2^{j+1}m}\big\rfloor,\qquad K_{-1}:=0.
\end{equation}
For $j\ge0$ we use
\[
B_j:=L^2m\,2^{3j/2}.
\]

In the following lemma, given $y,V\in[0,\infty)^n$, we will consider $y_i/V_i$; whenever $V_i=0$ we use the convention $y_i/V_i:=0$.

\begin{lemma}\label{lem:multiscale}
Given $m,n\in\N$, $L>0$, and a non-increasing vector $y\in[0,\infty)^n$ such that $y\ne0$ and $\|\pi_Ky\|_{\ell^K_{p,q}}\le L\,\Psi_2(K)$ for every $K\ge K_0$ (recall that $\pi_Ky=y$ for $K\ge n$), then there is a vector $V\in[0,\infty)^n$ with $\tn{V}_{r,s}\le7\Gamma$ such that $x_i:=(y_i/V_i)^2$ and $S_k:=\sum_{i\le k}x_i$ fulfill the following conditions:
\begin{enumerate}[label=\textup{(\roman*)}]
\item $S_k\le3B_0$ for $k\le K_0$;
\item $S_k\le8B_j$ and $x_k\le3\lambda^qB_je^{-2^jm}$ for $j\ge1$ and $K_{j-1}<k\le K_j$.
\end{enumerate}
\end{lemma}

\begin{proof}
For $K\in\N$ let $V^{(K)}:=V[\pi_K(y)]$ be the weight given by Lemma~\ref{lem:perscale} for the vector $\pi_K(y)\in[0,\infty)^{\min\{K,n\}}$. Let us define $V=(V_i)_{i\in\N}$ by $V_i:=V_i^{(K_j)}/2^{j/4}$ given that $K_{j-1}<i\le K_j$, $j\ge0$; from another point of view we can write
\[
V:=V^{(K_0)}+\sum_{j\ge1}2^{-j/4}\,V^{(K_j)}\,\1_{(K_{j-1},K_j]}.
\]
Using the bound in item (c) from Lemma~\ref{lem:perscale} and the triangle inequality, it follows
\[
\tn{V}\le\Gamma\Big(1+\sum_{j\ge1}2^{-j/4}\Big)\le7\Gamma.
\]

For $1\le k\le K_0$
\[
x_i:=\begin{cases}\big(y_i/V_i^{(K_0)}\big)^2&\text{if }y_i\ne0,\\ 0&\text{if }y_i=0,\end{cases}
\]
Notice that $V_i=V_i^{(K_0)}=0$ whenever $y_i=0$, which allows for a good definition of $x_i$. It is not hard to see that for every $1\le i\le\min\{K_0,n\}$, we have the following identity
\[
x_i=\|\pi_{K_0}y\|^{2q/s}_{\ell^{K_0}_{p,q}}\,i^{\frac qp-1}y_i^q,
\]
as appears in item (a) of Lemma~\ref{lem:perscale}, and, using the bound given there, we have
\[
S_k\le\|\pi_{K_0}y\|^2\le L^2\log(K_0+1)\le L^2(2m+1)\le3L^2m=3B_0.
\]

Given $j\ge1$ and $i\in(K_{j-1},K_j]$ it holds that $V_i\ge2^{-j/4}V_i^{(K_j)}$, which implies $x_i\le2^{j/2}\big(y_i/V_i^{(K_j)}\big)^2$. On the other hand, as $\log(K_j+1)\le2^{j+1}m+1\le3\cdot2^jm$, using items (a) and (b) from Lemma~\ref{lem:perscale} applied to $V^{(K_j)}$, it follows
\[
\sum_{K_{j-1}<i\le K_j}\bigg(\frac{y_i}{V_i^{(K_j)}}\bigg)^2\le L^2\log(K_j+1)\le3L^2m\cdot2^j,
\]
and, for every $K_{j-1}<i\le K_j$
\[
\bigg(\frac{y_i}{V_i^{(K_j)}}\bigg)^2\le\frac{\lambda^qL^2\log(K_j+1)}i\le\frac{3\lambda^qL^2m\cdot2^j}i.
\]
Multiplying each side of both inequalities by the factor $2^{j/2}$ we have
\[
\sum_{K_{j-1}<i\le K_j}x_i\le3B_j\qquad\text{and}\qquad x_i\le\frac{3\lambda^qB_j}i\qquad\text{for every }K_{j-1}<i\le K_j.
\]
Whenever $K_{j-1}<k\le K_j$ it holds that $k>e^{2^jm}$, and then the shown pointwise bound implies
\[
x_k\le3\lambda^qB_je^{-2^jm}.
\]
For the last inequality, using the geometric bound $\sum_{j=1}^J2^{3j/2}\le2^{3J/2}/(1-2^{-3/2})$, we have
\[
S_k\le3B_0+\sum_{j=1}^J3B_j=3L^2m\Big(1+\sum_{j=1}^J2^{3j/2}\Big)\le3L^2m\Big(2^{-3/2}+\frac1{1-2^{-3/2}}\Big)2^{3J/2}\le8B_J.\qedhere
\]
\end{proof}

It is worth highlighting the fact that the sequence $(B_j)_{j\in\N_0}$ has exponential growth, whereas the bound in item (ii) of the previous lemma has the term $e^{-2^jm}$, doubly exponential in $j$, which is why the construction works.

Now we are finally ready to prove Theorem~\ref{thm:coef} and then item (c) of Theorem~\ref{thm:main}; the following two subsections contain those proofs, respectively.

\subsection{Proof of Theorem~\ref{thm:coef}}\label{subsec:proof-coef}
Fix $(r,s)\in\Adm$, $m,n\in\N$ and $P\in\Pol(^m\C^n)$. Given a non-increasing $z\in[0,\infty)^n$ we may suppose $\|z\|_{X_{p,q}(\Psi_2)}=1$ using the homogeneity of $P$; then $\|\pi_Kz\|_{\ell^K_{p,q}}\le\Psi_2(K)$ for every $K\in\N$. Let $V$ be the weight given by Lemma~\ref{lem:multiscale} for the fixed value of $m$ and $n$ with $y=z$ and $L=1$ and consider
\[
W:=z+V,\qquad\tilde x_i:=(z_i/W_i)^2,\qquad\tilde S_k:=\sum_{i\le k}\tilde x_i.
\]
Using Lemma~\ref{lem:embedding} and the bound for $\tn{V}_{r,s}$ given in Lemma~\ref{lem:multiscale} we have $\tn{W}_{r,s}\le E+7\Gamma=:M$. Notice that $W\ge z$ and $W\ge V$; then $\tilde x_i\le1$ and $\tilde x_i=(z_i/W_i)^2\le(y_i/V_i)^2=x_i$, where $(x_i)_{1\le i\le n}$ are those defined in Lemma~\ref{lem:multiscale}, and hence
\[
\tilde S_k\le S_k=\sum_{i\le k}x_i,
\]
where, again, $(S_k)_{1\le k\le n}$ are those defined in Lemma~\ref{lem:multiscale}. Therefore, the bounds for $S_k$ and $x_i$ hold for $\tilde S_k$ and $\tilde x_i$.

Now we will use Lemma~\ref{lem:h}, with $\tau$ depending on $j$ (where $K_{j-1}<k\le K_j$), to bound $\Big(2^{m-1}\max_{1\le k\le n}\tilde x_k\,h_{m-1}(\tilde x_1,\dots,\tilde x_k)\Big)^{1/2}$.

For $k\le K_0$, we use $\tau=1/2$, which allows the hypothesis $\tau\max\limits_{1\le i\le k}\tilde x_i\le\dfrac12$ to be satisfied, and we have
\[
h_{m-1}(\tilde x_1,\dots,\tilde x_k)\le(1/\tau)^{m-1}4^{\tau\tilde S_k}\le2^{m-1}2^{3B_0}=2^{m-1}8^m,
\]
hence we obtain the following bound
\[
\Big(2^{m-1}\max_{1\le k\le K_0}\tilde x_k\,h_{m-1}(\tilde x_1,\dots,\tilde x_k)\Big)^{1/2}\le2^{\frac52m}.
\]
For $K_{j-1}<k\le K_j$ with $j\ge1$, let us take $\tau=(2\cdot2^{3j/2})^{-1}$, then $\tau\max\limits_{1\le i\le k}\tilde x_i\le\dfrac1{2\cdot2^{3j/2}}\le\dfrac12$ and using the bounds from Lemma~\ref{lem:multiscale} we have
\[
\tilde x_k\le x_k\le3\lambda^qm\,2^{3j/2}e^{-2^jm}\qquad\text{and}\qquad\tau\tilde S_k\le\tau S_k\le4m,
\]
this allows us to get the following inequality
\[
h_{m-1}(\tilde x_1,\dots,\tilde x_k)\le(1/\tau)^{m-1}4^{\tau\tilde S_k}\le\big(2^{3j/2+1}\big)^{m-1}4^{4m},
\]
and then
\begin{align*}
\Big(2^{m-1}\tilde x_k\,h_{m-1}(\tilde x_1,\dots,\tilde x_k)\Big)^{1/2}&\le\Big(2^{m-1}\,3\lambda^qm\,2^{3j/2}e^{-2^jm}\,2^{(3j/2+1)(m-1)}4^{4m}\Big)^{1/2}\\
&\le2^{m-1}2^{\frac{3jm}4}4^{2m}\,e^{-2^jm/2}\sqrt{3\lambda^qm}\\
&\le\sqrt{3\lambda^qm}\,2^{5m}\exp\Big(\frac m2\Big[\frac32j\log2-2^j\Big]\Big)\le\sqrt{3\lambda^qm}\,2^{5m},
\end{align*}
as $\frac32j\log2\le2^j$ for $j\ge1$.

Finally, since $\sup_{y\in B_{\ell_\infty^n}}|P(W\cdot y)|\le M^m\|P\|_{\Pol(^m\ell^n_{r,s})}$, using Lemma~\ref{lem:reduction} we have
\begin{align*}
\sum_{\alpha\in\Lambda(m,n)}|c_\alpha(P)|\,z^\alpha&\le e\,m\,\Big(2^{m-1}\max_{1\le k\le n}\tilde x_k\,h_{m-1}(\tilde x_1,\dots,\tilde x_k)\Big)^{1/2}\sup_{y\in B_{\ell_\infty^n}}|P(W\cdot y)|\\
&\le e\,m\,\Omega^m\,\|P\|_{\Pol(^m\ell^n_{r,s})}
\end{align*}
with $\Omega:=32\sqrt{3e\lambda^q}\,M$.\qed

Notice that, given $z\in\C^\N$, $z^*=|z|^*$; using the equivalence given in~\eqref{eq:rearranging}, Theorem~\ref{thm:coef} holds for every $z\in\C^n$, with $|z|^\alpha$ instead of $z^\alpha$. Using the terminology in~\cite{DMP09,GMM20a}, this states that the mixed unconditionality constants of the monomial basis satisfy
\[
\chi_M\big(\Pol(^m\ell^n_{r,s}),\Pol(^mY_n)\big)\le e\,m\,\Omega^m,
\]
uniformly in $n$, where $Y_n=(\C^n,\|\cdot\|_{X_{p,q}(\Psi_2)})$. Results such as~\cite[Theorem~5.1]{DMP09} and~\cite[Theorem~2.4]{GMM20a} relate this kind of estimation to inclusions of the form $\rho B_Y\subset\mon\Hi(B_X)$. As an example, given $2<r<\infty$, $s=r$ and $\frac12\le\frac1q<\frac12+\frac1r$, for $z\in B_{\ell_q^n}$, H\"older's inequality gives the bound
\[
\|z\|_{X_{p,p}(\Psi_2)}\le\sup_{k\le n}k^{\frac1p-\frac1q}\log(k+1)^{-1/2}\lesssim n^{\frac12+\frac1r-\frac1q}(\log n)^{-1/2},
\]
we can then get, using Theorem~\ref{thm:coef}, the following upper bound
\[
\chi_M\big(\Pol(^m\ell_r^n),\Pol(^m\ell_q^n)\big)^{1/m}\lesssim n^{\frac12+\frac1r-\frac1q}(\log n)^{-1/2},
\]
by~\cite[Lemma~2.2]{GMM20a} this yields the lower estimate $K(B_{\ell_r^n},B_{\ell_q^n})\gtrsim\sqrt{\log n}\,n^{-(\frac12+\frac1r-\frac1q)}$ for the mixed Bohr radius given in~\cite[Theorem~1.2]{GMM20a}.

\subsection{Proof of item (c) in Theorem~\ref{thm:main}}\label{subsec:proof-main}
\begin{proof}
The upper inclusion is Corollary~\ref{cor:upper-lorentz}. For the lower one, let $a:=\tn{z}_{r,s}<\frac13$ and $L:=\LL^{p,q}_{\Psi_2}(z)<A_1$; we may assume that $z\ne0$ and, by~\eqref{eq:rearranging}, that $z$ is non-increasing.

We will show that there is some starting point $m_0$ such that, given $n\in\N$, $m\ge m_0$ and any $f\in\Hi(B_{\ell_{r,s}})$ we have
\begin{equation}\label{eq:lo necesario}
\sum_{\alpha\in\Lambda(m,n)}|c_\alpha(f)z^\alpha|\le C^m\|f\|_{B_{\ell_{r,s}}},
\end{equation}
with $0<C<1$ independent of $m,n$. As Theorem~\ref{thm:coef} gives
\[
\sum_{|\alpha|=m}|c_\alpha(f)z^\alpha|\le e\,m\,\big(\Omega\|z\|_{X_{p,q}(\Psi_2)}\big)^m\|f\|_{B_{\ell_{r,s}}},
\]
for every $m$, we will use this for $m<m_0$, then summing over $m$ and taking limit on $n$ we have
\[
\sum_{\alpha\in\N_0^{(\N)}}|c_\alpha(f)z^\alpha|\le\|f\|_{B_{\ell_{r,s}}}+\sum_{1\le m<m_0}e\,m\,\big(\Omega\|z\|_{X_{p,q}(\Psi_2)}\big)^m\|f\|_{B_{\ell_{r,s}}}+\sum_{m\ge m_0}C^m\|f\|_{B_{\ell_{r,s}}}<\infty,
\]
and then $z\in\mon\Hi(B_{\ell_{r,s}})$.

To prove~\eqref{eq:lo necesario} let us fix $L'\in(L,A_1]$ and $n_0$ such that $\|\pi_Kz^*\|_{\ell^K_{p,q}}\le L'\Psi_2(K)$ for $K\ge n_0$. Recall the definition of $K_0(m)$ from~\eqref{eq:Kj}, let $m_0:=\big\lceil\frac12\log(n_0+1)\big\rceil$, so that $K_0(m)\ge n_0$ for every $m\ge m_0$.

Given $m\ge m_0$, $n\in\N$, notice that $y:=\pi_n(z)\in[0,\infty)^n$ is non-increasing, $y\ne0$, $\tn{y}\le a$ and $\|\pi_Ky\|_{\ell^K_{p,q}}\le L'\Psi_2(K)$ for $K\ge K_0$. Let $V$ be the weight given by Lemma~\ref{lem:multiscale} for $y$ and $L'$. Let us set
\[
\Gamma':=7\Gamma,\qquad\theta:=\frac5{12},\qquad t:=1/(5\Gamma'),
\]
and define
\[
W:=\frac y\theta+t\,V,\qquad x_i:=(y_i/W_i)^2.
\]
Then $\tn{W}\le a/\theta+t\Gamma'<\frac45+\frac15=1$, $x_i\le\theta^2$ and $x_i\le t^{-2}(y_i/V_i)^2$. Thus, with
\[
b:=L'^2/t^2=25\Gamma'^2L'^2\le\frac1{100},
\]
the bounds of Lemma~\ref{lem:multiscale} hold for $x$ with $L^2$ replaced by $b$.
More precisely, writing $S_k:=\sum_{i\le k}x_i$, items (i) and (ii) of Lemma~\ref{lem:multiscale} give
\[
\begin{aligned}
&S_k\le3bm, &&\text{for } k\le K_0,\\
&S_k\le8bm\,2^{3j/2}\quad\text{and}\quad x_k\le3\lambda^qbm\,2^{3j/2}e^{-2^jm}, &&\text{for } K_{j-1}<k\le K_j \text{ with } j\ge1.
\end{aligned}
\]
As in the proof of Theorem~\ref{thm:coef}, we will use Lemma~\ref{lem:h}, with $\tau$ depending on $j$ (where $K_{j-1}<k\le K_j$), to bound the quantities
\[
Q_k:=x_k\,h_{m-1}(x_1,\dots,x_k),\qquad 1\le k\le n,
\]
that appear in Lemma~\ref{lem:reduction}. The difference with that proof is that now we need to keep track of the constants, since in~\eqref{eq:lo necesario} the base $C$ must be smaller than $1$; this is where the values of $\theta$ and $t$ play their role.

For $k\le K_0$, we use $\tau=1/(2\theta^2)$, which allows the hypothesis $\tau\max_{1\le i\le k}x_i\le\frac12$ to be satisfied, as $x_i\le\theta^2$. Since $\tau S_k\le3bm/(2\theta^2)$, Lemma~\ref{lem:h} gives
\[
h_{m-1}(x_1,\dots,x_k)\le(1/\tau)^{m-1}4^{\tau S_k}\le(2\theta^2)^{m-1}4^{\frac{3bm}{2\theta^2}},
\]
and, using again that $x_k\le\theta^2$, we obtain the following bound
\[
2^{m-1}Q_k\le\theta^2\,(4\theta^2)^{m-1}4^{\frac{3bm}{2\theta^2}}\le(4\theta^2)^m\,4^{\frac{4bm}{\theta^2}}.
\]

For $K_{j-1}<k\le K_j$ with $j\ge1$, let us take $\tau=(2\theta^2\,2^{3j/2})^{-1}$; then
\[
\tau\max_{1\le i\le k}x_i\le\frac{\theta^2}{2\theta^2\,2^{3j/2}}\le\frac12
\qquad\text{and}\qquad
\tau S_k\le\frac{8bm\,2^{3j/2}}{2\theta^2\,2^{3j/2}}=\frac{4bm}{\theta^2},
\]
so that Lemma~\ref{lem:h} gives
\[
h_{m-1}(x_1,\dots,x_k)\le(2\theta^2)^{m-1}\,2^{\frac{3j(m-1)}2}\,4^{\frac{4bm}{\theta^2}}.
\]
Together with the bound for $x_k$, this allows us to get the following inequality
\[
\begin{aligned}
2^{m-1}Q_k&\le2^{m-1}(2\theta^2)^{m-1}\,2^{\frac{3j(m-1)}2}\,4^{\frac{4bm}{\theta^2}}\cdot3\lambda^qbm\,2^{\frac{3j}2}e^{-2^jm}\\
&=3\lambda^qbm\,(4\theta^2)^{m-1}\,4^{\frac{4bm}{\theta^2}}\exp\Big(m\Big[\frac32\,j\log2-2^j\Big]\Big)
\le3\lambda^qbm\,(4\theta^2)^{m-1}\,4^{\frac{4bm}{\theta^2}},
\end{aligned}
\]
as $\frac32j\log2\le2^j$ for $j\ge1$. As in the proof of Theorem~\ref{thm:coef}, the doubly exponential decay of $x_k$ in $j$ compensates the exponential growth of the bound for $S_k$, and the final bound does not depend on $j$.

Putting both cases together, and since $m\ge1$, we get
\[
2^{m-1}\max_{1\le k\le n}Q_k\le\max\Big\{1,\frac{3\lambda^qbm}{4\theta^2}\Big\}\,(4\theta^2)^m\,4^{\frac{4bm}{\theta^2}}\le C_1\,m\,\rho_0^m,
\]
where
\[
C_1:=\max\Big\{1,\frac{3\lambda^qb}{4\theta^2}\Big\}
\qquad\text{and}\qquad
\rho_0:=4\theta^2\cdot4^{4b/\theta^2}.
\]
Notice that $C_1$ does not depend on $m$ and $n$, and that $\rho_0<1$: since $4\theta^2=\frac{25}{36}$ and, as $b\le\frac1{100}$, $\frac{4b}{\theta^2}\le\frac{4\cdot144}{100\cdot25}=\frac{576}{2500}$, we have
\[
\rho_0\le\frac{25}{36}\cdot4^{576/2500}<0.96.
\]
The condition $\rho_0<1$ forces $4\theta^2<1$, that is, $\theta<\frac12$, while we needed $a<\theta$ to have $\tn{W}<1$; this is the origin of the restriction $a<\frac12$ discussed in Remark~\ref{rem:thirds}.

Now we apply Lemma~\ref{lem:reduction} with $y$ in place of $z$ and the weight $W$; this is possible since $W\ge y/\theta$, so that $W_i>0$ whenever $y_i>0$. Given $u\in B_{\ell_\infty^n}$, we have $|W\cdot u|\le W$ coordinate-wise, and then $\tn{W\cdot u}\le\tn{W}<1$; hence
\[
\sup_{u\in B_{\ell_\infty^n}}|P(W\cdot u)|\le\|P\|_{\Pol(^m\ell^n_{r,s})}\qquad\text{for every }P\in\Pol(^m\C^n).
\]
Using Lemma~\ref{lem:reduction} and the previous bound for $2^{m-1}\max_kQ_k$, we have
\[
\begin{aligned}
\sum_{\alpha\in\Lambda(m,n)}|c_\alpha(P)|\,y^\alpha
&\le e\,m\,\Big(2^{m-1}\max_{1\le k\le n}Q_k\Big)^{1/2}\sup_{u\in B_{\ell_\infty^n}}|P(W\cdot u)|\\
&\le e\,m\,(C_1m)^{1/2}\rho_0^{m/2}\,\|P\|_{\Pol(^m\ell^n_{r,s})}.
\end{aligned}
\]
Let $f\in\Hi(B_{\ell_{r,s}})$ and take $P$ to be the restriction of $P_m(f)$ to $\C^n$. Then $c_\alpha(P)=c_\alpha(f)$ for every $\alpha\in\Lambda(m,n)$ and, thanks to the Cauchy integral formulas, $\|P\|_{\Pol(^m\ell^n_{r,s})}\le\|P_m(f)\|_{B_{\ell_{r,s}}}\le\|f\|_{B_{\ell_{r,s}}}$. As $y=\pi_n(z)$, we have $y^\alpha=z^\alpha$ for $\alpha\in\Lambda(m,n)$, and therefore
\[
\sum_{\alpha\in\Lambda(m,n)}|c_\alpha(f)z^\alpha|\le e\,m\,(C_1m)^{1/2}\rho_0^{m/2}\,\|f\|_{B_{\ell_{r,s}}}
\]
for every $n\in\N$ and $m\ge m_0$. Finally, since $\rho_0^{1/2}<0.98$, there is $m_1\ge m_0$ such that $e\,m\,(C_1m)^{1/2}\rho_0^{m/2}\le(0.99)^m$ for every $m\ge m_1$. Hence~\eqref{eq:lo necesario} holds with $C=0.99$ for every $m\ge m_1$, and the argument at the beginning of the proof, with $m_1$ in place of $m_0$, shows that $z\in\mon\Hi(B_{\ell_{r,s}})$.
\end{proof}

\section{The multiplier principle and examples}\label{sec:further}

By the multiplier principle (Lemma~\ref{lem:multiplier}(b)) and Corollary~\ref{cor:Hb-linfty}, for every Banach sequence space $X$ we have
\[
X\cdot X_{2,2}(\Psi_2)=X\cdot\mon\Hb(\ell_\infty)\subset\mon\Hb(X).
\]
In this section we discuss when this inclusion is an equality for $X=\ell_{r,s}$. This question is closely related to the need for the multiscale factorization of Section~\ref{sec:lower}: as we explained at the end of Subsection~\ref{subsec:perscale}, $z\in X_{p,q}(\Psi_2)$ means that for every scale $K$ there is a suitable weight $W^{(K)}$, whereas $z\in X\cdot X_{2,2}(\Psi_2)$ essentially requires a single weight for all the scales. Let us begin with the case $s=\infty$, in which a single weight works for all the scales at once; this greatly simplifies the proof. In Subsection~\ref{subsec:not-optimal} we show that this is no longer possible for $s<\infty$, and we finish the section with some examples and the proof of Corollary~\ref{cor:lr}.

\subsection{The case \texorpdfstring{$s=\infty$}{s=infinity}}
Although the characterization of $\mon\Hb(\ell_{r,\infty})$ in Theorem~\ref{thm:product}(a) is~\cite[Corollary~6.3.3]{Man19}, we include a proof, since it shows clearly why a single weight is enough in this case. For $s=\infty$ the weights given by Lemma~\ref{lem:perscale} depend neither on the vector nor on the scale: $V[y]_i=i^{-1/r}$ for every $y$. This suggests factorizing $z^*$ through the single weight $w_k:=k^{-1/r}$, that is, writing $z_k^*=w_kU_k$ with $U_k:=k^{1/r}z_k^*$. The only difficulty is that $U$ is not necessarily non-increasing, while $X_{2,2}(\Psi_2)$ is defined in terms of the decreasing reordering; we overcome this using the pointwise bound in~\eqref{eq:pointwise}, which shows that the values of $U$ with large indices are small.

\begin{proof}[Proof of Theorem~\ref{thm:product}\textup{(a)}]
Let $p=\varphi(r)$, $\lambda=\lambda_{p,2}$ and $w_k=k^{-1/r}$. Let $z$ be such that $\LL:=\LL^{p,2}_{\Psi_2}(z)<\infty$; then $z\in c_0$ by~\eqref{eq:pointwise-X}, and we may take an injective function $\sigma\colon\N\to\N$ such that $|z_{\sigma(k)}|=z_k^*$ for every $k\in\N$ and $\supp z\subset\sigma(\N)$ (see Section~\ref{sec:prelim}). Let $U_k:=z_k^*/w_k=k^{1/r}z_k^*$. As $\frac1p-\frac12=\frac1r$, we have
\[
\sum_{k\le n}U_k^2=\sum_{k\le n}k^{\frac2p-1}(z_k^*)^2=\|\pi_nz^*\|^2_{\ell^n_{p,2}},\qquad n\in\N.
\]
Given $L'>\LL$ there is $n_0$ such that $\|\pi_nz^*\|_{\ell^n_{p,2}}\le L'\Psi_2(n)$ for $n\ge n_0$; then $\sum_{k\le n}U_k^2\le L'^2\log(n+1)$ for $n\ge n_0$ and, using the inequality in~\eqref{eq:pointwise},
\[
U_k^2=k^{\frac2r}(z_k^*)^2\le\lambda^2\,k^{\frac2r-\frac2p}\,\|\pi_kz^*\|^2_{\ell^k_{p,2}}\le\lambda^2L'^2\,\frac{\log(k+1)}k,\qquad k\ge n_0.
\]
Now we bound the sum of the $n$ largest values of $U$. Fix $n\ge n_0$ and a set $F\subset\N$ with $n$ elements. We split $F$ into the indices $k\le n$, for which we use the bound for $\sum_{k\le n}U_k^2$, and the (at most $n$) indices $k>n$, for which we use the previous pointwise bound and the fact that $x\mapsto\log(x+1)/x$ is decreasing. Taking the supremum over all such sets $F$ we obtain, for $n\ge n_0$,
\begin{equation}\label{eq:rearr}
\sum_{k\le n}(U_k^*)^2\le L'^2\log(n+1)+n\cdot\lambda^2L'^2\,\frac{\log(n+2)}{n+1}\le(1+\lambda^2)L'^2\log(n+2).
\end{equation}

Let us show the equalities in (a). Since $\|\pi_nz^*\|_{\ell^n_{p,2}}\le\|z\|_{X_{p,2}(\Psi_2)}\Psi_2(n)$ for every $n\in\N$, the same argument, replacing $L'$ by $\|z\|_{X_{p,2}(\Psi_2)}$ and $n_0$ by $1$, shows that~\eqref{eq:rearr} holds for every $n\in\N$ with $\|z\|_{X_{p,2}(\Psi_2)}$ instead of $L'$. Consider $W,u\in\C^\N$ given by
\[
W_{\sigma(k)}:=w_k,\quad u_{\sigma(k)}:=\frac{z_{\sigma(k)}}{w_k}\quad(k\in\N),\qquad W_j=u_j:=0\quad(j\notin\sigma(\N)).
\]
Then $z=W\cdot u$, $W^*=w\in\ell_{r,\infty}$ and $u^*=U^*$, so that $u\in X_{2,2}(\Psi_2)$. This shows that $X_{p,2}(\Psi_2)\subset\ell_{r,\infty}\cdot X_{2,2}(\Psi_2)$ and, using Corollary~\ref{cor:Hb-linfty}, Lemma~\ref{lem:multiplier}(b) and Corollary~\ref{cor:upper-lorentz}, we have
\[
X_{p,2}(\Psi_2)\subset\ell_{r,\infty}\cdot X_{2,2}(\Psi_2)=\ell_{r,\infty}\cdot\mon\Hb(\ell_\infty)\subset\mon\Hb(\ell_{r,\infty})\subset X_{p,2}(\Psi_2).
\]

For the inclusion concerning $\Hi(B_{\ell_{r,\infty}})$ we use the same idea, but now we need a weight in the open unit ball of $\ell_{r,\infty}$; as in the proof of Theorem~\ref{thm:main}(c), we normalize $w$ and add to it a multiple of $|z|$. Assume that $a:=\tn{z}_{r,\infty}$ satisfies $a+A\LL<1$, where $A=\sqrt{1+\lambda^2}\,\tn{w}_{r,\infty}$ is the constant in the statement, and set $c:=1/\tn{w}_{r,\infty}$. Let $v_{\sigma(k)}:=c\,w_k$ for $k\in\N$ and $v_j:=0$ for $j\notin\sigma(\N)$, so that $\tn{v}_{r,\infty}=1$. Since $c^{-1}\sqrt{1+\lambda^2}\,\LL=A\LL<1-a$, we may choose $t>0$ and $\theta\in(0,1)$ such that
\[
c^{-1}\sqrt{1+\lambda^2}\,\LL<t<1-a\qquad\text{and}\qquad\frac a\theta+t<1.
\]
Let $W:=|z|/\theta+t\,v$ and $u_j:=z_j/W_j$ ($u_j:=0$ if $W_j=0$). Then $\tn{W}_{r,\infty}\le a/\theta+t<1$, $z=W\cdot u$ and $|u_j|\le\theta$ for every $j$. Moreover, $W_{\sigma(k)}\ge tc\,w_k$ implies $|u_{\sigma(k)}|\le U_k/(tc)$, and $u_j=0$ for $j\notin\sigma(\N)$; thus $u^*\le(tc)^{-1}U^*$. Using~\eqref{eq:rearr} for every $L'>\LL$, we get
\[
\limsup_{n\to\infty}\frac1{\log n}\sum_{k\le n}(u_k^*)^2\le\frac{(1+\lambda^2)\LL^2}{(tc)^2}<1,
\]
where the last inequality follows from the choice of $t$. Hence $u\in\B$, and by~\eqref{eq:BXB} we conclude that $z\in B_{\ell_{r,\infty}}\cdot\B\subset\mon\Hi(B_{\ell_{r,\infty}})$.
\end{proof}

\subsection{The multiplier principle is not optimal for \texorpdfstring{$s<\infty$}{s<infinity}}\label{subsec:not-optimal}
Now we show why the multiscale factorization is needed when $s<\infty$: for $X=\ell_{r,s}$ with $2<r<\infty$ and $2\le s<\infty$ there is no factorization of the form
\[
\mon\Hb(X)=X\cdot\mon\Hb(\ell_\infty).
\]
Let us explain the idea of the proof before giving it. If $z=w\cdot u$ with $u\in X_{2,2}(\Psi_2)$, then $w_k^*$ has to be at least of the order of $z_k/u_k^*$, and the condition $w\in\ell_{r,s}$ becomes a lower bound for the size of $u^*$. We test this condition on the blocks of indices $[e^T,e^{2T})$, in which the logarithm of the index doubles, as for the scales $K_j(m)$ of Subsection~\ref{subsec:multiscale}. By Jensen's inequality, the condition $u\in X_{2,2}(\Psi_2)$ forces each of these blocks to contribute a fixed amount to the norm of $w$, and there are infinitely many disjoint blocks. This does not contradict Theorem~\ref{thm:main}: in the multiscale factorization the weight depends on the degree $m$, and its pieces beyond the scale $K_0(m)$ are damped by the factors $2^{-j/4}$.

\begin{proof}[Proof of Theorem~\ref{thm:product}\textup{(b)}]
Let $z_k:=k^{-1/p}\log(k+1)^{-1/s}$. As $z$ is non-increasing, we have
\[
\|\pi_nz\|^q_{\ell^n_{p,q}}=\sum_{k\le n}k^{\frac qp-1}z_k^q=\sum_{k\le n}k^{-1}\log(k+1)^{-q/s},
\]
which is of the order of $\log(n)^{1-q/s}$ (notice that $q/s<1$). Then $\|\pi_nz\|_{\ell^n_{p,q}}\asymp\log(n)^{\frac1q-\frac1s}=\log(n)^{1/2}$, and $z\in X_{p,q}(\Psi_2)$.

Suppose that $z=w\cdot u$ with $w\in\ell_{r,s}$ and $u\in X_{2,2}(\Psi_2)$; then there is $C>0$ such that $\sum_{k\le n}(u_k^*)^2\le C\log(n+1)$ for every $n\in\N$. Since $(wu)^*_{2k-1}\le w_k^*u_k^*$ and $z_{2k-1}\ge z_{2k}\ge c_1z_k$ with $c_1:=2^{-1/p-1/s}$, we have
\[
w_k^*\,u_k^*\ge z_{2k-1}\ge c_1z_k>0,
\]
and then $u_k^*>0$ and $w_k^*\ge c_1z_k/u_k^*$ for every $k\in\N$. Let us write $a_k:=k^{1/2}u_k^*$. Using that $\frac sr-1-\frac sp=-1-\frac s2$, we obtain
\[
\|w\|^s_{r,s}=\sum_kk^{\frac sr-1}(w_k^*)^s\ge c_1^s\sum_k\frac{k^{\frac sr-1-\frac sp}}{\log(k+1)}\,(u_k^*)^{-s}=c_1^s\sum_k\frac{a_k^{-s}}{k\log(k+1)}.
\]
We will show that the last series diverges, which is a contradiction. For $T\ge2$ let
\[
I_T:=\{k\in\N:\ e^T\le k<e^{2T}\}\qquad\text{and}\qquad\mu_T:=\sum_{k\in I_T}\frac1k,
\]
so that $\frac T2\le\mu_T\le T+1$. Since $\log(k+1)\le2T+1$ for every $k\in I_T$, we have
\[
\sum_{k\in I_T}\frac{a_k^2}k=\sum_{k\in I_T}(u_k^*)^2\le C(2T+1)
\qquad\text{and}\qquad
\sum_{k\in I_T}\frac{a_k^{-s}}{k\log(k+1)}\ge\frac1{2T+1}\sum_{k\in I_T}\frac{a_k^{-s}}k.
\]
Using Jensen's inequality for the convex function $x\mapsto x^{-s/2}$ and the probability measure $\frac1{k\mu_T}$ on $I_T$, together with the bounds for $\mu_T$, we get
\[
\sum_{k\in I_T}\frac{a_k^{-s}}{k\log(k+1)}\ge\frac{\mu_T}{2T+1}\Big(\frac1{\mu_T}\sum_{k\in I_T}\frac{a_k^2}k\Big)^{-s/2}\ge\frac16\,(6C)^{-s/2}.
\]
The sets $I_{2^i}$, $i\ge1$, are pairwise disjoint, so each of them contributes at least $\frac16(6C)^{-s/2}$ to the series, and the series diverges. Therefore $z\notin\ell_{r,s}\cdot X_{2,2}(\Psi_2)=\ell_{r,s}\cdot\mon\Hb(\ell_\infty)$, whereas, if $r<\infty$, $z\in X_{p,q}(\Psi_2)=\mon\Hb(\ell_{r,s})$ by Theorem~\ref{thm:main}.
\end{proof}

The sequence in Theorem~\ref{thm:product}(b) lies exactly on the border between the sets $\ell_{r,s}\cdot\mon\Hb(\ell_\infty)$ and $\mon\Hb(\ell_{r,s})$, as the following example shows.

\begin{example}\label{ex:scale}
Let $(r,s)\in\Adm$, $\gamma\ge0$ and $z^{(\gamma)}_k:=k^{-1/p}\log(k+1)^{-\gamma}$. For $s=\infty$ we have $q=2$ and $\|\pi_nz^{(\gamma)}\|^2_{\ell^n_{p,2}}=\sum_{k\le n}k^{-1}\log(k+1)^{-2\gamma}\le1+\log n$; then, by Theorem~\ref{thm:product}(a), $z^{(\gamma)}\in\mon\Hb(\ell_{r,\infty})=\ell_{r,\infty}\cdot\mon\Hb(\ell_\infty)$ for every $\gamma\ge0$.

The situation is different for $s<\infty$. As in the proof of Theorem~\ref{thm:product}(b),
\[
\|\pi_nz^{(\gamma)}\|^q_{\ell^n_{p,q}}=\sum_{k\le n}k^{-1}\log(k+1)^{-\gamma q},
\]
which is of the order of $\log(n)^{1-\gamma q}$ if $\gamma q<1$, and at most of the order of $\log\log(n+2)$ otherwise. Then:
\begin{enumerate}[label=\textup{(\alph*)}]
\item $z^{(\gamma)}\in\mon\Hb(\ell_{r,s})$ if and only if $\gamma\ge\frac1s$. This follows from the previous estimate and Theorem~\ref{thm:main}(a), since $\frac1q-\frac12=\frac1s$.
\item $z^{(\gamma)}\in\ell_{r,s}\cdot\mon\Hb(\ell_\infty)$ if and only if $\gamma>\frac1s$. Indeed, if $\gamma>\frac1s$ we may write $z^{(\gamma)}=\big(k^{-1/r}\log(k+1)^{-\gamma}\big)_k\cdot\big(k^{-1/2}\big)_k$, where the first factor belongs to $\ell_{r,s}$ because $\gamma s>1$, and the second one to $X_{2,2}(\Psi_2)=\mon\Hb(\ell_\infty)$; the case $\gamma=\frac1s$ is Theorem~\ref{thm:product}(b), and the case $\gamma<\frac1s$ follows from item (a) and Lemma~\ref{lem:multiplier}(b).
\end{enumerate}
For $s=r$, item (a) gives Corollary~\ref{cor:lr}(c).
\end{example}

We can now prove Corollary~\ref{cor:lr}, which collects the case $s=r$ of our results.

\begin{proof}[Proof of Corollary~\ref{cor:lr}]
For $s=r$ we have $\tn{\cdot}_{r,r}=\|\cdot\|_{\ell_r}$ and $q=p$, so the description of $\mon\Hb(\ell_r)$ and the two inclusions for $\mon\Hi(B_{\ell_r})$ are given by Theorem~\ref{thm:main} and Corollary~\ref{cor:upper-lorentz}. Item (a) follows from Theorem~\ref{thm:main}(c), since its hypothesis means that $\LL^{p,p}_{\Psi_2}(z)=0$; this is the case, for instance, if $z\in\ell_{\varphi(r)}$, because the numerator $\|\pi_nz^*\|_{\ell^n_p}$ is then bounded by $\|z\|_{\ell_{\varphi(r)}}$. For item (b), if $z\in\mon\Hi(B_{\ell_r})$, then $\LL^{p,p}_{\Psi_2}(z)\le A_2$, so $\|z\|_{X_{p,p}(\Psi_2)}<\infty$ and, by the inequality in~\eqref{eq:pointwise-X} (with $\lambda_{p,p}=1$),
\[
z_n^*\le\|z\|_{X_{p,p}(\Psi_2)}\,\log(n+1)^{1/2}\,n^{-\frac12-\frac1r},\qquad n\in\N,
\]
which implies that $z\in\ell_{\varphi(r)+\varepsilon}$ for every $\varepsilon>0$. Item (c) is Example~\ref{ex:scale}(a) with $s=r$.
\end{proof}

We finish with a simple sufficient condition for monomial convergence, which shows how the classical inclusion from~\cite[Example~4.9]{DMP09} fits into our description.

\begin{remark}\label{rem:holder}
Let $(r,s)\in\Adm$ and $z\in\ell_{p,s}$. Using Hölder's inequality with exponents $\frac sq$ and $(\frac sq)'$, we have
\[
\|\pi_nz^*\|_{\ell^n_{p,q}}\le\|z\|_{\ell_{p,s}}\Big(\sum_{k\le n}\frac1k\Big)^{\frac1q-\frac1s}\le\|z\|_{\ell_{p,s}}\,(1+\log n)^{1/2},
\]
since $\frac1q-\frac1s=\frac12$. Therefore, $\ell_{\varphi(r),s}\subset X_{p,q}(\Psi_2)=\mon\Hb(\ell_{r,s})$. For $s=r$ this gives $\ell_{\varphi(r),r}\subset\mon\Hb(\ell_r)$, which contains the inclusion $\ell_{\varphi(r)}\subset\mon\Hb(\ell_r)$ that follows from~\cite[Example~4.9]{DMP09} and Proposition~\ref{prop:union}. In this case the inclusion is also a direct consequence of the multiplier principle: we may write $z^*=(k^{1/2}z_k^*)_k\cdot(k^{-1/2})_k$, where $\|(k^{1/2}z_k^*)_k\|_{\ell_r}=\|z\|_{\ell_{\varphi(r),r}}$ and $(k^{-1/2})_k\in X_{2,2}(\Psi_2)=\mon\Hb(\ell_\infty)$.
\end{remark}

\section*{Acknowledgments}
This article continues the work in the PhD thesis of the author~\cite{Man19}, who is very grateful to his PhD advisors, Daniel Galicer and Santiago Muro, for all their support, knowledge, time and friendship, which contributed both to the thesis and to his understanding of sets of monomial convergence. Some of the problems discussed here were the starting point of a great team formed by Andreas Defant and Mieczys{\l}aw Masty{\l}o together with Galicer, Muro and the author of this article; the author is very grateful to all of them for many invaluable conversations about mathematics, some of which certainly influenced the decision to study these topics and the ideas in this article. The author used Claude, an AI model developed by Anthropic, for language editing, stylistic revision and general consultation during the preparation of this manuscript.

\end{document}